\documentclass[final,5p,times,twocolumn]{elsarticle}
\usepackage[T1]{fontenc}
\usepackage[utf8]{inputenc}
\usepackage{microtype}
\usepackage{amsmath,mathtools,bm,amssymb}
\usepackage{graphicx}
\usepackage{booktabs,tabularx,array,multirow}
\usepackage[table]{xcolor}
\usepackage{caption}
\usepackage{hyperref}
\usepackage{url}
\usepackage{ragged2e}
\usepackage{balance}
\usepackage{dblfloatfix}
\usepackage{placeins}

\graphicspath{{figures/}}
\definecolor{navy}{HTML}{17324D}
\definecolor{blue}{HTML}{2F6B9A}
\definecolor{teal}{HTML}{2A9D8F}
\hypersetup{colorlinks=true,linkcolor=navy,citecolor=blue,urlcolor=teal}
\journal{Energies}
\biboptions{numbers,sort&compress}

\newcommand{\Fpot}{\mathcal{F}^{\mathrm{pot}}}
\newcommand{\Facc}{\mathcal{F}^{\mathrm{acc}}}
\newcommand{\Fnet}{\mathcal{F}^{\mathrm{net}}}
\newcommand{\Ffirm}{\mathcal{F}^{\mathrm{firm}}}
\newcommand{\Freal}{\mathcal{F}^{\mathrm{real}}}

\begin{document}
\raggedbottom
\begin{frontmatter}

\title{Deliverable Electric-Vehicle Flexibility for Power-System Operation and Markets: A Critical Review}

\author[scu]{Jing Huang}
\author[scu]{Jiale Guo}
\author[cdivtc]{Xialin Zhang}
\author[eppei]{Yang Chen}
\author[nw]{Qingtao Li}
\author[scu]{Chenjia Gu\corref{cor1}}\ead{gcj0629@scu.edu.cn}
\cortext[cor1]{Corresponding author.}
\address[scu]{College of Electrical Engineering, Sichuan University, Chengdu, China}
\address[cdivtc]{School of Intelligent Manufacturing and Automobile, Chengdu Vocational and Technical College of Industry, Chengdu 610218, Sichuan, China}
\address[eppei]{China Electric Power Planning and Engineering Institute (EPPEI), China}
\address[nw]{The Northwest Branch of State Grid Corporation of China, Xi'an 710049, China}

\begin{abstract}
Transport electrification creates a large distributed flexibility resource, but EV battery and charger capacity cannot be equated with flexibility that a power-system operator can depend on. Mobility, user control rights, aggregation error, distribution-network constraints, uncertain availability, service-duration requirements, and market rules progressively restrict the capability that can be committed and delivered. This review develops a unified framework for \emph{deliverable EV flexibility}, distinguishing four progressively constrained capability sets---potential, accessible, network-feasible, and firm---and treating realized response as an ex-post outcome. The literature is organized around the engineering decisions that different methods support. Aggregation methods are compared by the information retained from heterogeneous vehicles; network methods by the stage at which distribution feasibility is enforced; commitment models by the reliability statement attached to a bid; and market models by the commercial coupling internalized by the aggregator. Representative studies are examined to identify what each family can establish and which interfaces remain outside its scope. The synthesis shows that a large literature can estimate, aggregate, schedule, and monetize EV flexibility, yet the same flexibility quantity is rarely preserved from vehicle states through network feasibility, market commitment, activation, measurement, and settlement. Five recurring failure modes are identified: information loss during aggregation, inconsistent propagation of uncertainty, fragmented mobility--network--market representations, validation that stops before realized delivery, and market products that incompletely reflect flexibility quality. Corresponding research priorities are developed for information-preserving aggregation, end-to-end confidence propagation, interoperable interface models, delivery-oriented benchmarks, and deliverability-aware qualification and certification. The resulting perspective shifts EV-grid research from estimating nominal MW toward establishing how much flexibility survives successive engineering interfaces and can be credibly committed, physically delivered, empirically verified, and remunerated.
\end{abstract}



\end{frontmatter}

\begin{figure*}[t]
\centering
\includegraphics[width=\textwidth]{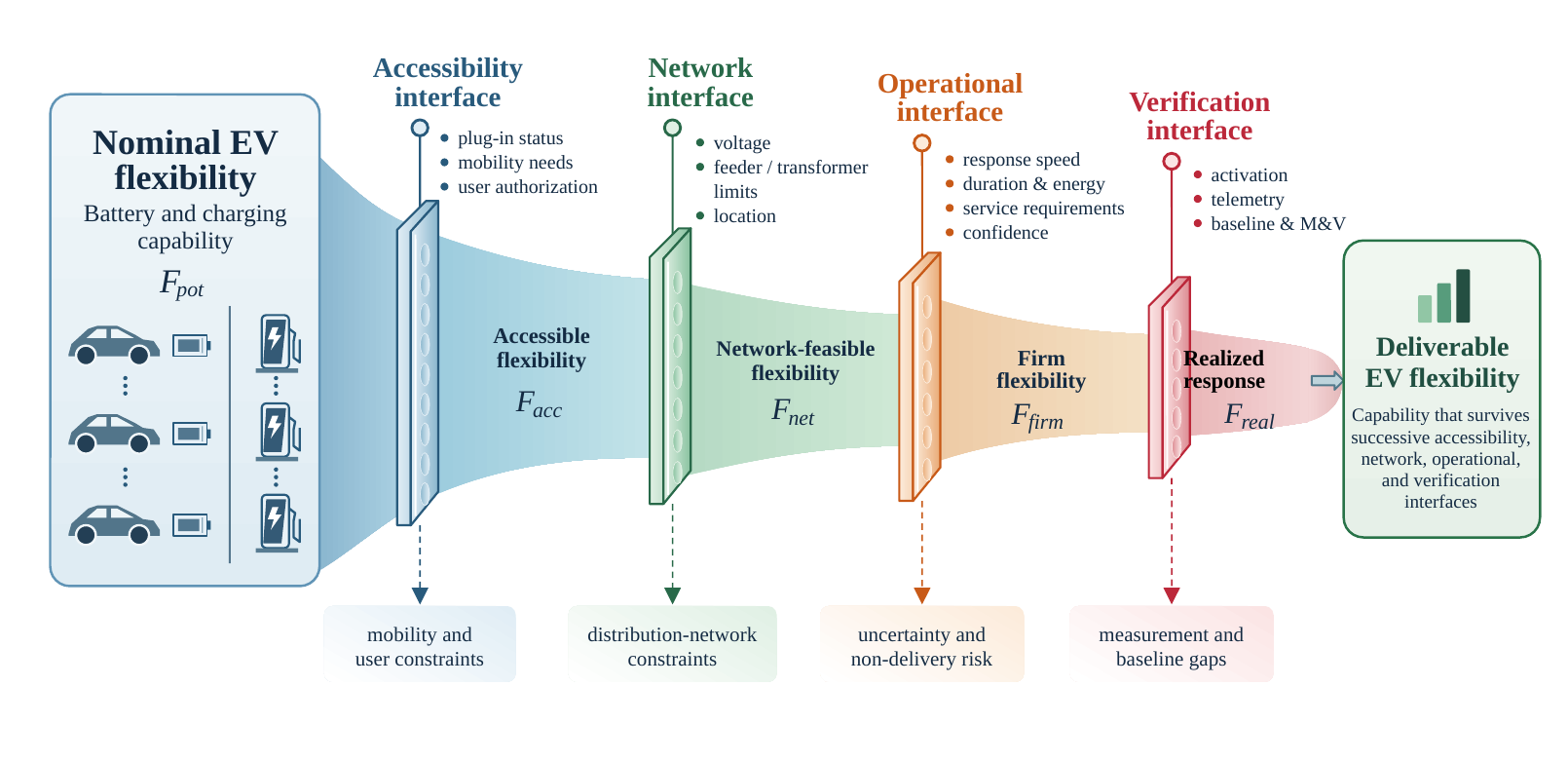}
\caption{Motivation for a deliverability-centred view of EV flexibility. Nominal battery and charging capability is progressively reduced by mobility and user accessibility, distribution-network feasibility, service-specific firmness, and the response that is ultimately measured after activation.}
\label{fig:motivation}
\end{figure*}

\section{Introduction}
\label{sec:introduction}

Transport electrification is changing the role of road vehicles in power systems. Electric vehicles (EVs) are simultaneously new electricity demand, distributed storage, controllable power-electronic loads, and mobile energy carriers. Global electric-car sales exceeded 20 million in 2025 \cite{IEA2026GEO}. As EV penetration grows, charging demand is becoming an increasingly material consideration for distribution-system operation. If charging is unmanaged, coincident evening demand can increase feeder peaks, accelerate transformer aging, and exacerbate voltage and thermal constraints \cite{ClementNyns2010,Deilami2011,Pieltain2011,Muratori2018,SarkerTransformer2017}. Conversely, the same charging load can be shifted in time, curtailed relative to an uncontrolled baseline, or reversed through vehicle-to-grid (V2G) operation. This dual character has motivated a large literature in which EVs provide energy arbitrage, frequency regulation, reserve, congestion management, renewable-energy balancing, and other grid services \cite{KemptonTomic2005a,KemptonTomic2005b,TomicKempton2007,LundKempton2008,GuilleGross2009,Lopes2011,Han2010,Sortomme2011Charging,Sortomme2012Scheduling}.

EV flexibility originates largely from temporal slack between connection and departure: vehicles are often parked for substantially longer than the time required to satisfy mobility-related charging demand. Aggregating this slack across many heterogeneous vehicles can produce a controllable resource whose power rating is comparable with conventional storage or demand-response portfolios. Early V2G studies therefore asked how much capacity a vehicle fleet could theoretically provide and whether the associated market revenues could offset battery and infrastructure costs \cite{KemptonTomic2005a,TomicKempton2007}. Later work added scheduling, bidding, aggregation, and uncertainty models \cite{Vagropoulos2013,BessaMatos2013,BessaMatos2014,GonzalezVaya2015,Sarker2016}. Together, these studies established that coordinated EV fleets can provide substantial flexibility while preserving mobility and creating system value. System-level planning studies further show that this flexibility can interact with generation mix and transmission expansion, so its value is not confined to short-term arbitrage or ancillary services \cite{Gunkel2020}.

A different question becomes decisive as EV participation moves from simulation toward system operation: \emph{how much of this flexibility can the power system actually rely on?} A fleet with 100~MW of nominal charger capacity does not necessarily constitute a 100~MW resource. Some vehicles will be travelling, unplugged, or close to their required departure energy. Some owners will not grant control or will override an event. Aggregate models may overstate feasible trajectories when heterogeneous constraints are compressed. Charging power that is feasible at the fleet level may violate feeder voltage, line, phase, or transformer limits. A flexibility quantity forecast several hours ahead may not remain available when an ancillary-service signal arrives. Even a technically feasible response has limited market value if it does not meet product duration, telemetry, qualification, baseline, and settlement requirements. The quantity ultimately observed at the meter is therefore the end of a sequence of contractions rather than a direct consequence of battery capacity.

This review calls the capability that survives this sequence \emph{deliverable EV flexibility}. The term is used deliberately to distinguish the engineering resource available to an operator from the broader notion of flexibility potential. Deliverability is not an intrinsic attribute of an EV battery. It is a time-, location-, service-, and confidence-dependent property that emerges across interfaces linking vehicles, users, aggregators, distribution system operators (DSOs), transmission or market operators, and settlement systems. Recent studies expose individual parts of this distinction. Aggregate-feasible-region methods seek conservative inner approximations that can be passed to upper-level markets \cite{BarotTaylor2017,AlTaha2025}; data-driven studies show how real charging behavior reshapes available flexibility \cite{Sadeghianpourhamami2018,Dong2025}; distribution-level work explicitly distinguishes aggregator flexibility from energy flexibility that is deliverable under network constraints \cite{Baharvandi2025}; and probability-guaranteed or risk-averse formulations convert uncertain capability into commitments with an explicit confidence or non-performance margin \cite{HuPGFR2026,WangRisk2025}. These developments point toward a common problem, but they remain distributed across research communities that use different models and success criteria.

Existing reviews organize these literatures along other axes. Broad EV/V2G syntheses cover grid impacts, charging architectures, communication, converter technology, grid services, economics and policy \cite{Richardson2013,YilmazKrein2013,Mwasilu2014,Habib2015,Tan2016,PearreRibberink2019,Wan2024V2G,Goncearuc2024,Eltohamy2025}. Aggregator-focused reviews classify fleet aggregation, scheduling and market participation models \cite{CortesBorray2020,NazariHeris2022}, while distribution- and service-oriented syntheses organize DSO use cases, ancillary/flexibility services and coordination requirements \cite{GonzalezVenegas2021,Sevdari2022,SuWangStrbac2025}. Recent reviews also systematize charging behavior \cite{Shariatzadeh2025}, reinforcement-learning and demand-response optimization approaches \cite{QiuRLReview2023,Kakkar2024}, and charging-station operation under market and grid interaction \cite{Ghanbari2025}. Other reviews concentrate on aggregator business models, user acceptance, market mechanisms, or ancillary-service provision \cite{ZhengMarketReview2025,Anggraini2025,LiuAcceptance2025,V2GAncillaryReview2025}. These perspectives answer questions such as what services EVs can provide, how fleets can be scheduled, which market designs enable participation, and which factors affect adoption. They do not, however, consistently trace the same flexibility quantity from vehicle-level potential through aggregation, network feasibility, operational commitment, activation, measurement, and settlement. As a result, \emph{deliverability may be demonstrated at one interface while being assumed at another}. A market model may represent bidding uncertainty in detail but treat the fleet as an ideal battery; a distribution model may resolve voltages and phases but assume deterministic user availability; a behavioral study may model participation heterogeneity without asking how its uncertainty propagates into a market commitment.

Table~\ref{tab:review_positioning} positions the present review against these established streams. The present review adopts \emph{deliverability across interfaces} as its organizing axis, tracing where nominal flexibility is reduced, which information must be retained as capability passes between decision layers, and how a technically feasible response becomes a reliable and verifiable product. This framing now has direct regulatory and operational relevance because market access for distributed resources is expanding while interoperability and settlement requirements are becoming more explicit. For example, FERC Order~2222 requires U.S. regional market rules to accommodate distributed-energy-resource aggregations, including EVs and charging equipment, while addressing locational, metering, telemetry, and coordination requirements \cite{FERC2222}. ISO~15118-20 introduced communication support for bidirectional power transfer, and IEEE~3334-2026 now provides a recommended practice for market-based EV-grid integration with explicit attention to real-time measurement for V2G settlement \cite{ISO1511820,IEEE3334}. These developments increase the practical importance of distinguishing a modeled flexibility envelope from a qualified and accountable resource.

\begin{table*}[t]
\centering
\caption{Positioning of this review relative to major EV-grid review streams. Symbols indicate the typical emphasis of each stream rather than universal coverage of every publication.}
\label{tab:review_positioning}
\scriptsize
\begin{tabularx}{\textwidth}{>{\bfseries}p{2.8cm} *{6}{>{\centering\arraybackslash}p{1.25cm}} X}
\toprule
Review stream & Vehicle-level capability & Aggregation & Network feasibility & System operation & Markets & Realized delivery & Typical organizing question \\
\midrule
Broad V2G integration reviews & $\checkmark$ & $\triangle$ & $\triangle$ & $\checkmark$ & $\triangle$ & $\triangle$ & What technologies and services enable V2G? \\
Aggregator and optimization reviews & $\checkmark$ & $\checkmark$ & $\triangle$ & $\checkmark$ & $\checkmark$ & $\triangle$ & How should EV fleets be coordinated and scheduled? \\
Distribution-network reviews & $\triangle$ & $\triangle$ & $\checkmark$ & $\checkmark$ & $\triangle$ & $\triangle$ & How do EVs affect and support local networks? \\
Market and business-model reviews & $\triangle$ & $\checkmark$ & $\triangle$ & $\checkmark$ & $\checkmark$ & $\triangle$ & How can EV flexibility access markets and create revenue? \\
User-acceptance reviews & $\triangle$ & $\triangle$ & -- & $\triangle$ & $\triangle$ & -- & What determines user willingness to participate? \\
\textbf{This review} & $\checkmark$ & $\checkmark$ & $\checkmark$ & $\checkmark$ & $\checkmark$ & $\checkmark$ & \textbf{How much flexibility survives the full delivery chain and can be relied on?} \\
\bottomrule
\end{tabularx}
\end{table*}

The review distinguishes four progressively constrained capability sets and the set of verified delivery outcomes:
\begin{equation}
\Fpot \supseteq \Facc \supseteq \Fnet \supseteq \Ffirm \supseteq \Freal .
\label{eq:hierarchy_intro}
\end{equation}
Here, \(\Fpot\) is the technical power--energy flexibility implied by battery and charger limits; \(\Facc\) is the subset accessible after mobility and user constraints are considered; \(\Fnet\) is the subset compatible with distribution-network operation; and \(\Ffirm\) is the service-specific capability that can be credibly committed at a stated confidence. Under a common time horizon, location, operating condition, service definition, and measurement basis, these capability sets are progressively nested. We denote by \(\Freal\) the set of empirically verified response trajectories that satisfy the corresponding service and delivery requirements, giving \(\Freal\subseteq\Ffirm\). An individual activation is represented by the observed trajectory \(\bm p^{\mathrm{real}}\in\Freal\); this inclusion applies to qualified, compliant delivery, while deviations and non-delivery remain measurable performance outcomes. This framework assigns each source of flexibility loss to a distinct engineering interface and separates \emph{capacity estimation} from \emph{resource qualification}.

\begin{figure*}[t]
\centering
\includegraphics[width=\textwidth]{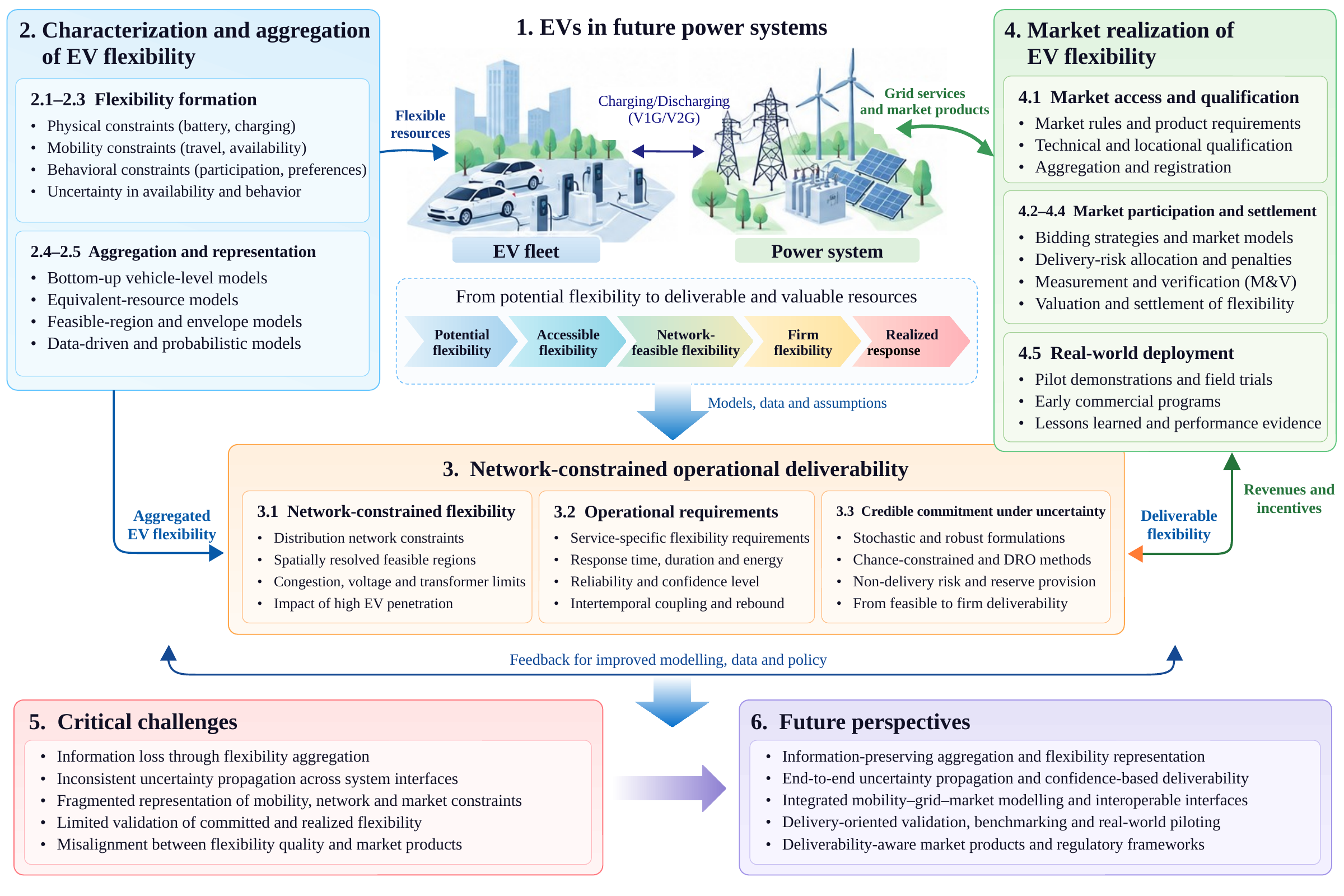}
\caption{Overall framework of the review. EV flexibility is traced from vehicle- and user-side formation and aggregation, through network-constrained operational deliverability, to market qualification, participation, verification, and real-world realization. The central delivery chain distinguishes four progressively constrained capability sets---potential, accessible, network-feasible, and firm flexibility---and tracks realized response as an ex-post outcome. The lower panels connect the identified deliverability gaps to corresponding future research directions.}
\label{fig:architecture}
\end{figure*}

The remainder of the review is organized around three sequential engineering questions, as summarized in Fig.~\ref{fig:architecture}. Section~\ref{sec:characterization} examines how vehicle-level physical, mobility, and behavioral constraints are transformed into aggregate flexibility representations, with a focus on what information is preserved or lost. Section~\ref{sec:deliverability} asks how network constraints, coordination interfaces, service requirements, uncertainty, and intertemporal coupling convert aggregate capability into dependable operational flexibility. Section~\ref{sec:market} examines how firm capability is qualified, committed, activated, measured, verified, settled, and demonstrated in real deployments. Section~\ref{sec:challenges} then diagnoses five structural points at which current approaches lose deliverability, while Section~\ref{sec:future} formulates corresponding research requirements. The review therefore moves from \emph{flexibility characterization}, through \emph{engineering deliverability}, to \emph{market realization}.

\section{Characterization and Aggregation of EV Flexibility}
\label{sec:characterization}

\begin{figure}[t]
\centering
\includegraphics[width=0.98\columnwidth]{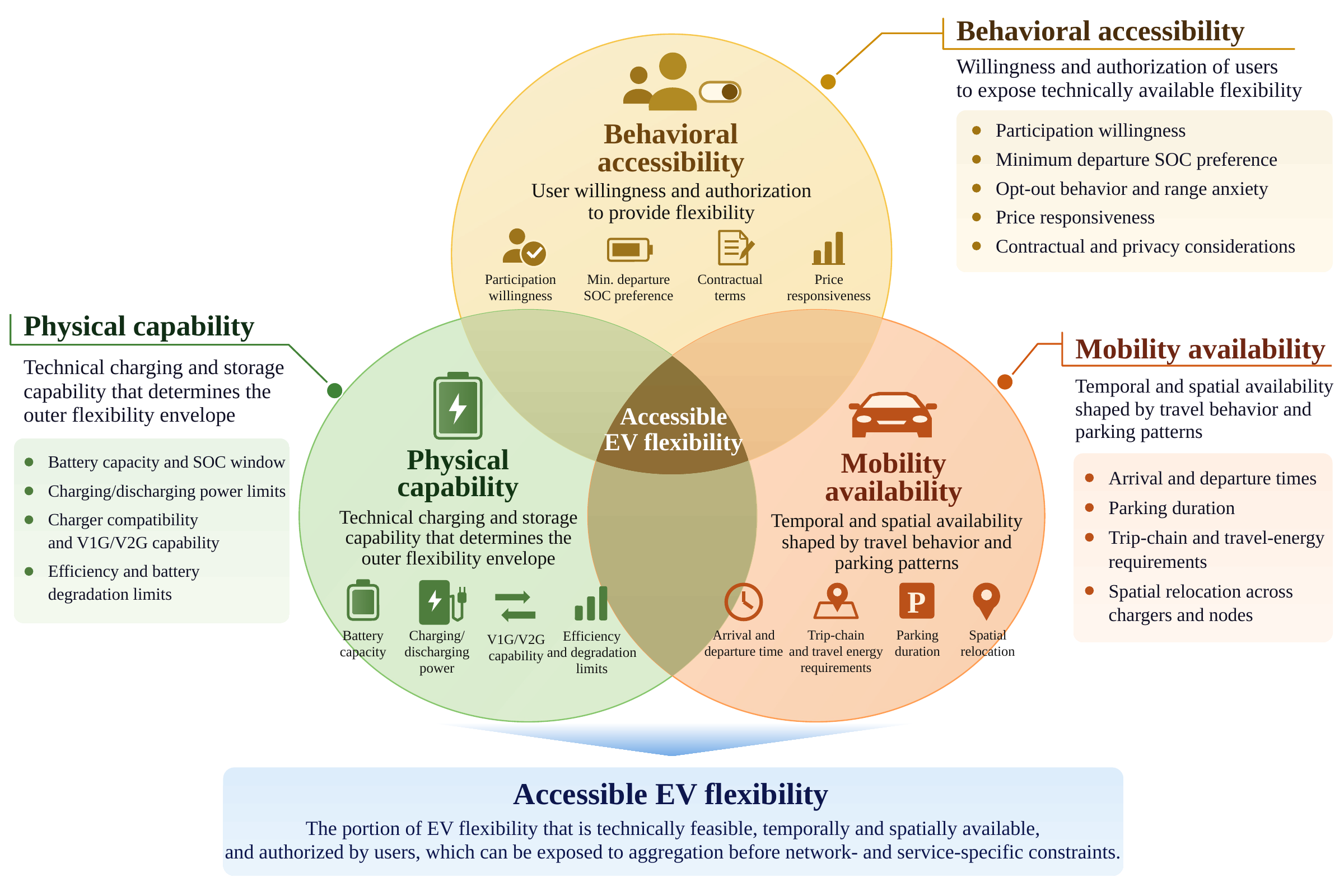}
\caption{Formation of accessible EV flexibility from physical, mobility, and behavioral constraints. Physical capability defines the technical flexibility envelope through battery and charging limits; mobility determines its temporal and spatial availability; and behavioral accessibility reflects user willingness and authorization. Their intersection constitutes the accessible EV flexibility that can be exposed to aggregation before network and service-specific constraints are considered.}
\label{fig:formation}
\end{figure}

The first requirement for deliverability is a credible description of the flexibility that exists before grid-level constraints are imposed. This is more demanding than calculating connected battery capacity. At the vehicle-to-aggregator stage, accessible EV flexibility is jointly formed by three distinct mechanisms: the physical capability of batteries and chargers, the temporal and spatial availability created by mobility, and the behavioral or contractual accessibility granted by users. Figure~\ref{fig:formation} summarizes these three boundaries, which are examined separately below before fleet aggregation is introduced. These vehicle-level constraints must then be compressed into a fleet representation without discarding information that later determines feasibility. The central problem of this section is therefore \emph{inference}: what capability can an aggregator expose to higher-level decision makers without overstating what its fleet can actually realize?

\subsection{Definition and dimensions of EV flexibility}
\label{subsec:def}

Flexibility is often reported as a power quantity---for example, the maximum upward or downward adjustment available at a particular time. Such a scalar is useful for dispatch but incomplete as a resource description. A 10~MW reduction that can be sustained for five minutes is not equivalent to 10~MW sustained for four hours; a response available only behind a congested feeder is different from one distributed across unconstrained locations; and a quantity available with 60\% probability is not equivalent to the same quantity guaranteed with 99\% confidence. EV flexibility is therefore better represented as a feasible set of power trajectories conditional on state and context, consistent with set-based demand-response and EV aggregation formulations that characterize capability through admissible trajectories rather than a single capacity value \cite{Alizadeh2014,BarotTaylor2017,AlTaha2025},
\begin{equation}
\mathcal{F}(\bm{z}) = \left\{\bm{p}: g(\bm{p},\bm{z})\le 0,\; h(\bm{p},\bm{z})=0\right\},
\label{eq:flex_general}
\end{equation}
where \(\bm{p}\) is a charging/discharging trajectory and \(\bm{z}\) contains battery states, connection windows, mobility requirements, user constraints, and other information relevant to feasibility. When uncertainty is material, \(\bm{z}\) is itself random and the capability must additionally carry a confidence description.

Downstream decisions require at least five attributes: power magnitude, energy budget, activation time, sustainable duration, and location. A sixth---confidence---becomes necessary whenever the resource is committed ahead of activation. Response speed, ramping capability, symmetry between upward and downward response, and recovery requirements refine these dimensions for specific services. The purpose of a flexibility representation is thus not to retain every detail of every vehicle, but to retain the smallest set of attributes from which the next actor can infer feasibility. This decision-dependent view explains why no single EV flexibility metric is sufficient across distribution planning, frequency regulation, congestion management, and capacity applications; empirical flexibility studies likewise distinguish power, energy, time or session-dependent indicators rather than reporting only charger capacity \cite{Sadeghianpourhamami2018,Striani2024,Dong2025}.

 \(\Fpot\) describes the outer technical envelope implied by batteries and chargers. \(\Facc\) removes portions that are inaccessible because vehicles are absent, energy is reserved for mobility, or users do not grant control. \(\Fnet\) further removes trajectories that violate electrical-network limits, and \(\Ffirm\) incorporates service requirements and uncertainty margins. Under a common service definition and measurement basis, the empirically verified set of compliant response trajectories, \(\Freal\), is contained in \(\Ffirm\). Each observed activation is denoted by \(\bm p^{\mathrm{real}}\in\Freal\); non-delivery and out-of-envelope responses are recorded separately as performance deviations. Thus, the five levels retain the nested structure shown in the review framework while distinguishing a set of verified delivery outcomes from an individual observed trajectory.

This distinction also clarifies the role of a baseline. For unidirectional smart charging, upward system flexibility may mean reducing charging relative to an uncontrolled or scheduled reference, while downward flexibility may mean increasing consumption. In V2G operation, both charging modulation and power export can contribute. A generic response can therefore be expressed as
\begin{equation}
\Delta p_t = p_t - p_t^{\mathrm{ref}},
\label{eq:baseline_def}
\end{equation}
where the meaning of \(p_t^{\mathrm{ref}}\) depends on the application. During ex-ante flexibility characterization, this reference may be an optimized no-service schedule or a preferred charging trajectory. During settlement, it becomes a counterfactual baseline whose credibility affects measured performance. Conflating these two uses can create apparent flexibility in optimization that cannot later be verified economically; baseline-design studies for aggregated EV charging show that the counterfactual itself can change measured response and incentives \cite{Afentoulis2025}, and Section~\ref{subsec:mv} returns to this issue.

\begin{table*}[t]
\centering
\caption{Operational meaning of the five-stage deliverability chain used in this review.}
\label{tab:flex_levels}
\scriptsize
\begin{tabularx}{\textwidth}{>{\bfseries}p{2.6cm} p{3.1cm} X X}
\toprule
Capability & Dominant constraints & Main question & Typical information needed \\
\midrule
Potential, \(\Fpot\) & battery energy, SOC, charger power, efficiency, V1G/V2G architecture & What could the connected technology do in principle? & battery and charger parameters, current SOC \\
Accessible, \(\Facc\) & mobility, connection, departure energy, user participation and override & What capability can the aggregator actually control? & arrival/departure, trip energy, user contract/preferences, connection state \\
Network-feasible, \(\Fnet\) & voltage, line/transformer loading, phase balance, local generation and demand & What capability can be delivered at a location without violating grid limits? & spatial allocation, network model/state, local uncertainty \\
Firm, \(\Ffirm\) & service response, duration, uncertainty, intertemporal coupling, risk margin & What capability can be credibly committed for a specified service? & service rules, forecasts/distributions, confidence or risk preference \\
Realized response, \(\bm p^{\mathrm{real}}\) & activation, communication/control performance, user overrides, metering and baseline & What response was actually delivered and can be verified? & telemetry, meter data, activation signal, baseline methodology \\
\bottomrule
\end{tabularx}
\end{table*}

\subsection{Formation of accessible EV flexibility}
\label{subsec:accessible_formation}

\noindent\textit{1) Physical capability and technical constraints.}\quad
At the individual-vehicle level, battery and charger equations define the outer physical boundary. For a connected EV \(i\), a simplified discrete-time model can be written as
\begin{align}
E_{i,t+1} &= E_{i,t}+\eta_i^{\mathrm{ch}}p^{\mathrm{ch}}_{i,t}\Delta t
-\frac{1}{\eta_i^{\mathrm{dis}}}p^{\mathrm{dis}}_{i,t}\Delta t-e^{\mathrm{trip}}_{i,t},\\
0 &\le p^{\mathrm{ch}}_{i,t}\le a_{i,t}\bar p_i^{\mathrm{ch}},\qquad
0\le p^{\mathrm{dis}}_{i,t}\le a_{i,t}\bar p_i^{\mathrm{dis}},\\
\underline E_i &\le E_{i,t}\le \overline E_i,
\label{eq:vehicle}
\end{align}
where \(a_{i,t}\) denotes electrical connection, \(e^{\mathrm{trip}}_{i,t}\) captures mobility energy use, and discharge is zero for V1G-only vehicles. Departure requirements impose additional constraints such as \(E_{i,t_i^{\mathrm{dep}}}\ge E_i^{\mathrm{req}}\). This elementary formulation already shows why nameplate battery energy is not synonymous with flexibility: the controllable headroom is the energy between current state, physical bounds, and future mobility requirements over the remaining connection interval.

The physical boundary is technology dependent. Charger rating constrains instantaneous response, whereas battery capacity and SOC constrain duration; converter losses and charge/discharge efficiencies determine how much energy must subsequently be recovered. Comparative charging studies further show that battery capacity, charging power and access to charging infrastructure materially change charging-demand profiles and network peaks \cite{DixonBell2020}, while station-side limits such as the number of charging points and aggregate station power can bind otherwise feasible schedules \cite{WuJi2023}. V2G adds export capability but also introduces cycling, warranty and degradation costs that are absent from pure charging deferral. Degradation is not a fixed penalty per discharged kWh. Bishop et al. found severe lifetime impacts under some repeated V2G duty assumptions \cite{Bishop2013}, whereas Wang et al. showed that degradation from frequency regulation or occasional peak-shaving can remain small relative to driving and calendar ageing when temperature, itinerary and service duty are represented explicitly \cite{WangDeg2016}. Uddin et al. further showed that the charging trajectory itself can alter degradation, so grid service is not synonymous with additional wear \cite{Uddin2017}. These apparently different findings are consistent once the boundary conditions are made explicit: chemistry, temperature, depth of discharge, service energy throughput and the no-service charging counterfactual all change the marginal wear. Recent flexibility formulations therefore attach cycling limits or degradation costs to feasible trajectories rather than treating every point inside the technical envelope as economically interchangeable \cite{BatteryDegradationFlex2026,Sagaria2025}; reviews of V2G-enabled demand response likewise identify battery degradation as a service- and duty-dependent constraint that should be represented explicitly rather than by a universal wear factor \cite{LeippiReview2022}. These constraints define the outer technical capability, but they do not determine when or where that capability is electrically available. That second boundary is imposed by vehicle mobility.

\par\medskip
\noindent\textit{2) Mobility-dependent flexibility availability.}\quad
Mobility introduces a more distinctive boundary. Unlike stationary batteries, EVs are not continuously connected to the grid and their energy state evolves when they travel. Arrival and departure times determine the interval during which control is possible; trip energy creates a future energy obligation; and spatial relocation changes which feeder, building, charging station, or market zone can access the vehicle. A flexible resource can therefore disappear electrically when it leaves a charger even though its battery remains physically capable. This is why an EV fleet should not be modeled simply as stationary storage with a reduced energy capacity.

Early scheduling studies commonly treated arrival, departure and required energy as fixed inputs or stylized random variables, while probabilistic charging models made travel habits, plug-in time, mileage and charging frequency explicit \cite{UlHaq2018}. Large empirical datasets have since changed what can be inferred about this boundary. Sadeghianpourhamami et al. clustered hundreds of thousands of charging sessions and showed that session-level flexibility is strongly conditioned on recurrent user patterns rather than a single generic parking profile \cite{Sadeghianpourhamami2018}. Powell et al. constructed a probabilistic framework from observed driver groups and charging-segment choices that scaled to millions of vehicles, illustrating how behavioral mixture weights can alter aggregate load scenarios without changing the vehicle stock \cite{Powell2022}. Li et al. used real-world activity chains to identify which users have sufficient idle parking time for load shifting \cite{LiFlex2025}, while Striani et al. quantified short- and long-duration flexibility at charging-cluster level and found the result to be sensitive to connection capacity and requested energy \cite{Striani2024}. Mobility can also create spatial rather than only temporal choice: fast-charging-station studies show that drivers' location choice creates spatially correlated flexibility, while trip-chain equilibrium models link route/charger choice to where charging is ultimately exposed to the grid \cite{LiuFCS2024,Tang2025}. Price-mediated charging navigation further shows that charging time, energy, station, and route choices can be reshaped jointly by tariff signals and coupled power--transport conditions \cite{HuangNavigation2022,HuangPESGM2024}. Related power--gas distribution planning also couples EV/GV traffic flows with the spatial and temporal distribution of charging demand when coordinating electrical and gas storage \cite{GuJointStorage2021}. More broadly, reviews of dynamic-pricing charging strategies show that tariff design can shift charging schedules and thereby change the temporal availability exposed to aggregators \cite{Amin2020}. The common mechanism is therefore sharper than the usual statement that ``mobility is uncertain'': mobility determines the connection interval, energy obligation and electrical location that jointly define the controllable trajectory set.

One individual measure of charging slack is
\begin{equation}
s_i = (t_i^{\mathrm{dep}}-t_i^{\mathrm{arr}})-\frac{E_i^{\mathrm{req}}-E_i^{\mathrm{arr}}}{\eta_i^{\mathrm{ch}}\bar p_i^{\mathrm{ch}}},
\label{eq:slack}
\end{equation}
for a unidirectional charger under simplified assumptions. Positive \(s_i\) indicates that energy can be shifted within the connection window. However, this scalar still ignores the trajectory dependence of flexibility: consuming slack early can reduce later flexibility, and a trip or early departure can remove it altogether. Consequently, mobility-aware models retain cumulative energy bounds or endpoint constraints rather than only instantaneous power margins. The cross-day bidding literature highlights a related issue: cutting optimization horizons at midnight can create artificial energy independence even though vehicles and their charging obligations continue across market days \cite{CrossDay2024}. This is an example of how a modeling boundary, rather than a physical limitation, can create or destroy apparent flexibility.

Mobility therefore converts technical capability into time- and location-dependent availability. For commuter fleets, connection timing and departure-energy requirements can dominate; for workplace managed charging, parking duration may be the principal source of temporal slack; and for public or en-route charging, spatial relocation can determine which network node can access the resource. Even when this mobility-conditioned capability is physically present at a charger, however, it is not necessarily controllable by an aggregator. The remaining contraction from available to accessible flexibility is behavioral and contractual, which is treated next.

\par\medskip
\noindent\textit{3) Behavioral and contractual accessibility.}\quad
Connection does not imply control authority. EV owners may impose minimum departure SOC, demand immediate charging, override control events, refuse V2G discharge, or participate only under specific compensation and notification conditions. These behavioral and contractual conditions create a distinction between \emph{available} flexibility---the mobility-conditioned capability physically present at a charger---and \emph{accessible} flexibility---the capability an aggregator is contractually and behaviorally able to dispatch. Treating all connected vehicles as controllable therefore overstates \(\Facc\) even when the battery and mobility models are exact.

Empirical evidence separates at least three behavioral constraints that power-system models often conflate: \emph{participation} (whether a user joins), \emph{control rights} (which actions are authorized after joining), and \emph{event compliance} (whether the authorized action is actually allowed to continue). Choice experiments show that participation depends not only on compensation but also on guaranteed range, contract structure and battery-related assurances \cite{Parsons2014,BaileyAxsen2015}. Field experience adds a second layer. Schmalfu{\ss} et al. found that users could accept smart charging in daily life when departure settings remained understandable and reliable \cite{Schmalfuss2015}, while Will and Schuller identified perceived control and usefulness as material determinants of smart-charging acceptance \cite{Will2016}. V2G-specific studies likewise identify inconvenience, degradation concerns and loss of autonomy as participation barriers, with Dutch driver surveys and longitudinal trial evidence showing that acceptance depends on concrete contract and use conditions rather than a generic pro-V2G attitude \cite{GeskeSchumann2018,vanHeuveln2021,Neaimeh2025,LiuAcceptance2025}. Finally, observed charging is highly heterogeneous even among enrolled or habitual users: driver-specific charging predictability varies substantially across users and contexts \cite{Kreft2024}. Controlled evidence also shows that behavioral interventions are not interchangeable: monetary incentives can increase smart-charging flexibility whereas informational nudges need not produce the same response \cite{Marxen2023}. These distinctions matter because participation uncertainty changes fleet size, control-right constraints shrink the feasible set deterministically, and event compliance creates non-delivery risk after a commitment has already been made.

For power-system models, the appropriate lesson is not to reproduce the full consumer-behavior literature. It is to distinguish user constraints that are \emph{declared and enforceable} from those that remain \emph{latent and stochastic}. A user-declared minimum departure energy can be represented as a deterministic lower bound. A contractual opt-out probability, unexpected trip, or manual override may be better treated as a random event. Price-responsive participation can be represented endogenously when the aggregator chooses incentives. Bilevel time-of-use pricing under multiple charging-behavior scenarios provides a recent example in which charging and discharging responses are coupled explicitly to the tariff decision \cite{HuangBilevelTOU2026}. These cases create different information requirements and different risks. A deterministic preference that is communicated in advance shrinks the feasible set but does not create delivery uncertainty; an unobserved behavioral response may leave the nominal set unchanged while lowering the probability that a committed trajectory is realizable.

Contract design therefore acts as an engineering interface between behavioral uncertainty and aggregator control. Market-facing flexibility studies confirm the same mechanism from the energy-provider side: stricter minimum-SOC preferences and less frequent plug-in behavior reduce both the feasible charging region and its spot-market value \cite{ChemudupatyFlex2025}. An aggregator offering higher compensation may recruit more vehicles or obtain broader control rights, expanding \(\Facc\), but also increasing procurement cost. Conversely, restrictive user guarantees reduce the exposed flexibility while making delivery more dependable. Planning models that jointly optimize contract terms and ancillary-service participation illustrate this coupling \cite{Muqbel2024}. The underlying trade-off can be expressed schematically as
\begin{equation}
\max_{c}\; V\!\left(\Facc(c)\right)-C^{\mathrm{user}}(c),
\label{eq:contract}
\end{equation}
where contract \(c\) affects both the flexibility accessible to the aggregator and the compensation or service guarantees required by users. This makes user participation part of flexibility formation rather than an external adoption issue.

\subsection{Aggregation of heterogeneous EV flexibility}
\label{subsec:aggregation}

An operator cannot generally optimize millions of vehicle-level constraints. Aggregation is therefore unavoidable. The critical question is how to compress heterogeneous feasible sets into an upper-level representation without removing information that later determines deliverability. This review uses a stable discriminating axis: \emph{the amount and type of lower-level information retained in the aggregate capability}. On this axis, four families are particularly useful: bottom-up vehicle models, equivalent-resource models, feasible-region models, and data-driven or learning-based representations.

\noindent\textit{Bottom-up vehicle models.}\quad
Bottom-up formulations preserve individual SOC dynamics, connection windows, charger ratings and user constraints. They are physically transparent and naturally disaggregation-feasible because the upper-level result is assembled from explicit vehicle decisions. Early regulation and coordinated-charging studies used this structure directly \cite{Han2010,Sortomme2011Charging,Sortomme2012Scheduling}; scalable decentralized and three-step coordination schemes then reduced the central communication burden without discarding the vehicle model itself \cite{Gan2013,Ma2013,Vandael2013}. Transport-based aggregate control provides another variant: Bashash and Fathy represented a population through a transport model whose state distribution evolves under charging control, preserving a mechanistic link between population state and renewable-tracking response \cite{Bashash2012}. The scope of this family is therefore clear: it is strongest when the decision maker needs vehicle-level feasibility, allocation or control, but weak as an external market/network interface because the information object grows with fleet size and exposes detailed user states.

\par\medskip
\noindent\textit{Equivalent-resource models.}\quad
Equivalent-battery or virtual-battery models compress a fleet into aggregate power bounds, energy bounds, and a virtual state. Their appeal is direct compatibility with economic dispatch and market optimization. Instead of communicating thousands of individual trajectories, the aggregator exposes a small set of linear constraints resembling stationary storage. Virtual-battery representations have been used for multi-timescale energy management and market participation \cite{VirtualBattery2019}. More recent work focuses explicitly on whether aggregate schedules can always be disaggregated back to individual EVs, because an economical aggregate solution has little value if no feasible vehicle-level allocation exists. Robust virtual-battery formulations can reserve margins or construct constraints so that day-ahead and real-time schedules remain disaggregation-feasible under uncertainty \cite{ParkRobustVB2026}.

The main limitation is structural: equivalent batteries tend to suppress heterogeneity. Two fleets can have the same aggregate energy and power bounds but very different departure distributions, locational concentration, or response asymmetry. If the omitted detail is irrelevant to the upper-level decision, the compression is efficient. If it affects network or service feasibility, the model can overstate deliverability. Equivalent-resource models should therefore be judged not by similarity to a battery but by whether their states are sufficient statistics for the intended downstream decision.

\par\medskip
\noindent\textit{Feasible-region and envelope models}\quad
Feasible-region methods expose the set of admissible aggregate trajectories rather than a single equivalent state. This line of work grew from broader demand-response formulations that treated aggregate flexibility as a geometric object to be characterized and passed to an upper-level optimizer \cite{Alizadeh2014}. For EVs, individual power-energy-time constraints generate polytopes, envelopes, zonotopes or related sets; exact aggregation may be expressed through Minkowski sums or special combinatorial structure, but generic exact computation becomes difficult for large heterogeneous fleets. Approximation methods therefore construct inner or outer regions. Inner approximations are especially relevant to deliverability because they trade some flexibility volume for a conservative guarantee that any exposed trajectory can be realized. Barot and Taylor developed concise approximations for collections of polytopic loads \cite{BarotTaylor2017}. Al Taha et al. later formulated efficient maximum-volume inner approximations for EV populations and emphasized compliance with upper-level market rules \cite{AlTaha2025}. Recent generalized-polymatroid results show that important classes of individual flexibility sets admit exact and computationally efficient aggregate representations, sharpening the distinction between approximation error and irreducible uncertainty \cite{MukhiExact2026}. Related work on scalable aggregate-flexibility quantification and EV grouping shows that structured representations can substantially reduce computational burden while retaining an explicit aggregate-flexibility object \cite{PandaTindemans2024,Yan2026Grouping}. This set-based line of work provides a natural interface between fleet physics and external scheduling.

The choice between inner and outer approximation is not a minor numerical detail. An outer approximation is useful for estimating theoretical potential but can include non-realizable trajectories; an inner approximation is smaller but more suitable for firm commitment. The deliverability-oriented criterion is therefore
\begin{equation}
\mathcal{F}^{\mathrm{inner}}\subseteq \mathcal{F}^{\mathrm{true}}\subseteq \mathcal{F}^{\mathrm{outer}},
\label{eq:inner_outer}
\end{equation}
with the acceptable conservatism determined by the cost of under-utilization relative to non-delivery. The best approximation for market participation may differ from the best approximation for network planning because each downstream application values different boundary information.

\par\medskip
\noindent\textit{Data-driven and learning-based representations}\quad
Data-driven approaches infer future states or flexibility directly from observed charging sessions and contextual variables. Their scope differs from feasible-region methods: they are strongest where the difficult object is not the battery constraint but the \emph{distribution of future connection and demand states}. Helmus et al. derived user/session typologies from observed charging records \cite{Helmus2020}, Powell et al. used clustered graphical models to generate probabilistic charging scenarios at very large scale \cite{Powell2022}, and Genov et al. compared tree- and cluster-based forecasts of parking duration and energy demand for flexibility scheduling \cite{Genov2024}. Multi-node learning can exploit common structure across locations, while recent real-world studies identify flexible users or estimate cluster flexibility from charging histories \cite{Gilanifar2021,LiFlex2025,Striani2024}. Data-driven V2G studies provide the same type of interface from observed charging status, estimating aggregate flexibility directly from operational data rather than only from stylized fleet states \cite{Jang2023}. Learning therefore improves state inference and calibration, but it does not remove the need for a feasible control model: a statistically plausible power trajectory may still violate an unobserved departure-energy, charger or network constraint.

For deliverability, learning-based representations therefore require two forms of validation: predictive calibration and physical consistency. The first asks whether stated probabilities match realized outcomes; the second asks whether predicted flexibility can be disaggregated and delivered without constraint violation. Hybrid approaches that learn uncertain states or parameters while retaining a physics-based feasible region may therefore offer a more defensible interface than unconstrained black-box predictions. Table~\ref{tab:aggregation} summarizes the four families using the deliverability-relevant criteria of information retention, scalability, disaggregation feasibility, and downstream suitability.

\begin{table*}[t]
\centering
\caption{Critical comparison of EV fleet flexibility representations.}
\label{tab:aggregation}
\scriptsize
\begin{tabularx}{\textwidth}{>{\bfseries}p{2.6cm} p{2.8cm} X X X}
\toprule
Representation & Retained information & Main strength & Main deliverability risk & Best suited interface \\
\midrule
Bottom-up vehicle models & individual SOC, connection, charger and user constraints & high physical fidelity; direct vehicle allocation & high data/computation burden; difficult external interface & internal fleet scheduling, small/medium fleets \\
Equivalent aggregate/virtual battery & aggregate power, energy and virtual state & compact, linear and market compatible & heterogeneity, location and detailed temporal constraints may disappear & day-ahead scheduling and economic optimization \\
Feasible region/envelope & aggregate admissible trajectories and coupling constraints & explicit capability object; conservative inner regions can guarantee disaggregation & region construction may be costly; projection can remove network-relevant information & aggregator--operator coordination \\
Data-driven / probabilistic & empirical dependence on context and stochastic states & captures complex behavior and updates with data & predictive accuracy does not guarantee physical feasibility or out-of-sample calibration & online flexibility estimation and uncertainty characterization \\
\bottomrule
\end{tabularx}
\end{table*}

Aggregation is useful because it removes information, but deliverability fails when it removes the \emph{wrong} information. Model compression is usually framed as a trade-off between accuracy and computational burden. For cross-interface delivery, the stricter criterion is \emph{decision sufficiency}: does the representation retain every state needed by the next layer to determine feasibility, reliability, and value? Section~\ref{sec:deliverability} shows why location, uncertainty, and temporal coupling are frequent examples of information that cannot be discarded safely.

\subsection{Uncertainty-aware flexibility representation}
\label{subsec:uncertainty_rep}

Even a physically exact fleet model cannot predict future flexibility perfectly because arrival, departure, trip energy, connection state, user response and service activation are uncertain. Systematic reviews of uncertainty treatment in EV-integrated grids confirm that stochastic, robust, probabilistic and related formulations address different uncertainty objects and therefore imply different guarantees \cite{Auza2023}. The deterministic set \(\mathcal{F}\) therefore describes capability conditional on a state that may not be known when commitment occurs. The literature can be separated by \emph{what uncertainty object is passed to the decision layer}: scenarios/distributions, uncertainty sets, or confidence-indexed capability regions. This distinction is more informative than classifying papers by solver.

\subsubsection{Scenario- and distribution-based representations}
Scenario models preserve multiple realizations of mobility, prices or activation and are suitable when dependence structures and expected economic outcomes matter. Stochastic aggregator models use these scenarios to schedule energy and reserve jointly, while probabilistic charging models estimate the state distributions from observed drivers \cite{Vagropoulos2013,GonzalezVaya2015,Sarker2016,Powell2022}. Receding-horizon demand-response formulations further update stochastic EV-demand information as operation unfolds, illustrating how uncertainty representation can be refreshed rather than frozen at day-ahead commitment \cite{Zanvettor2024}. Their scope is broad, but the external operator still receives either a scenario set or an optimized schedule rather than a compact guarantee about what remains feasible. Scenario reduction and out-of-sample calibration therefore become part of the deliverability problem.

\subsubsection{Robust and ambiguity-aware representations}
Robust formulations replace an estimated probability distribution by an uncertainty set and protect a schedule against all modeled realizations. Distributionally robust models add a second layer by protecting against a family of probability distributions, which is useful when mobility samples are limited or non-stationary. Robust aggregation can reserve sufficient fleet margin before the capability is exposed upstream \cite{MukhiRobust2025}; distributionally robust EV scheduling similarly converts ambiguous driver availability into more conservative reserve commitments \cite{LiAmbig2025}. These models provide stronger ex-ante guarantees than expected-value scheduling, but their scope is determined by the uncertainty set: excessive sets hide usable flexibility, while misspecified sets give a false sense of firmness.

\subsubsection{Confidence-indexed feasible regions}
A third family makes the reliability level itself part of the flexibility object rather than embedding it only in an objective function or reserve margin. This representation is especially natural for an aggregator--operator interface because the operator can trade capability volume against confidence explicitly.

A particularly useful conceptual object is a confidence-indexed feasible region,
\begin{equation}
\mathcal{F}(\alpha)=\left\{\bm{p}: \Pr\big(\bm{p}\in\mathcal{F}^{\mathrm{true}}(\bm{z})\big)\ge \alpha\right\},
\label{eq:confidence_region}
\end{equation}
where \(\alpha\) is the confidence that an announced trajectory remains feasible under uncertain states. Probability-guaranteed feasible-region methods make this relationship explicit, allowing a wider low-confidence region and a narrower high-confidence region to coexist rather than collapsing uncertainty into a single derating coefficient \cite{HuPGFR2026}. The same logic underlies risk-aware market bids that reserve energy or power capacity to reduce penalties for non-performance \cite{WangRisk2025}.

Calibration is critical. A region labeled 95\% reliable has operational meaning only if approximately 95\% of relevant future realizations actually remain feasible under conditions comparable with deployment. Historical data may not be representative when charging behavior, EV models, tariffs, or infrastructure change. Rare coincidence events---many vehicles leaving early during a high regulation call, for example---may be poorly estimated from average behavior. For this reason, uncertainty representation must be linked to validation and updating rather than treated as a one-time statistical preprocessing step.

Uncertainty also interacts with aggregation. If each vehicle is represented probabilistically and the fleet is then reduced to a deterministic aggregate battery, uncertainty has effectively disappeared at the interface even though the physical cause remains. Conversely, summing individual worst-case bounds can be excessively conservative because vehicle uncertainties may diversify. The required operation is therefore neither to ignore nor simply add uncertainty, but to propagate the dependence structure relevant to aggregate availability. This issue becomes more difficult after spatial aggregation because charging behavior may be correlated by work schedules, weather, local events, or common tariffs.

The output of Section~\ref{sec:characterization} is therefore not a universal flexibility number. It is a fleet-level capability whose meaning depends on retained physical, mobility, behavioral, temporal, and probabilistic information. Even a perfectly characterized \(\Facc\), however, is still an \emph{aggregator-side} resource. Whether it is deliverable to the power system depends on where vehicles are connected, the state of the distribution network, the service requested, and the confidence required for commitment. Those additional contractions are the subject of the next section.

\FloatBarrier

\section{Network-Constrained Operational Deliverability}
\label{sec:deliverability}

Fleet characterization establishes what an aggregator can plausibly control; it does not establish what the grid can accommodate or what a system operator can safely commit. Deliverability is created by a second sequence of constraints. First, flexibility must be electrically feasible at the locations where vehicles are connected. Second, the representation passed between aggregator, DSO, and transmission or market operator must preserve enough information for each actor to assess feasibility. Third, the resulting resource must satisfy the response, duration, energy, and reliability requirements of a specific service. Finally, uncertainty and intertemporal coupling require a margin between the largest network-feasible capability and the smaller quantity that can be credibly committed. This section traces the contraction from \(\Facc\) to \(\Fnet\) and then to \(\Ffirm\).

\begin{figure}[t]
\centering
\includegraphics[width=0.98\columnwidth]{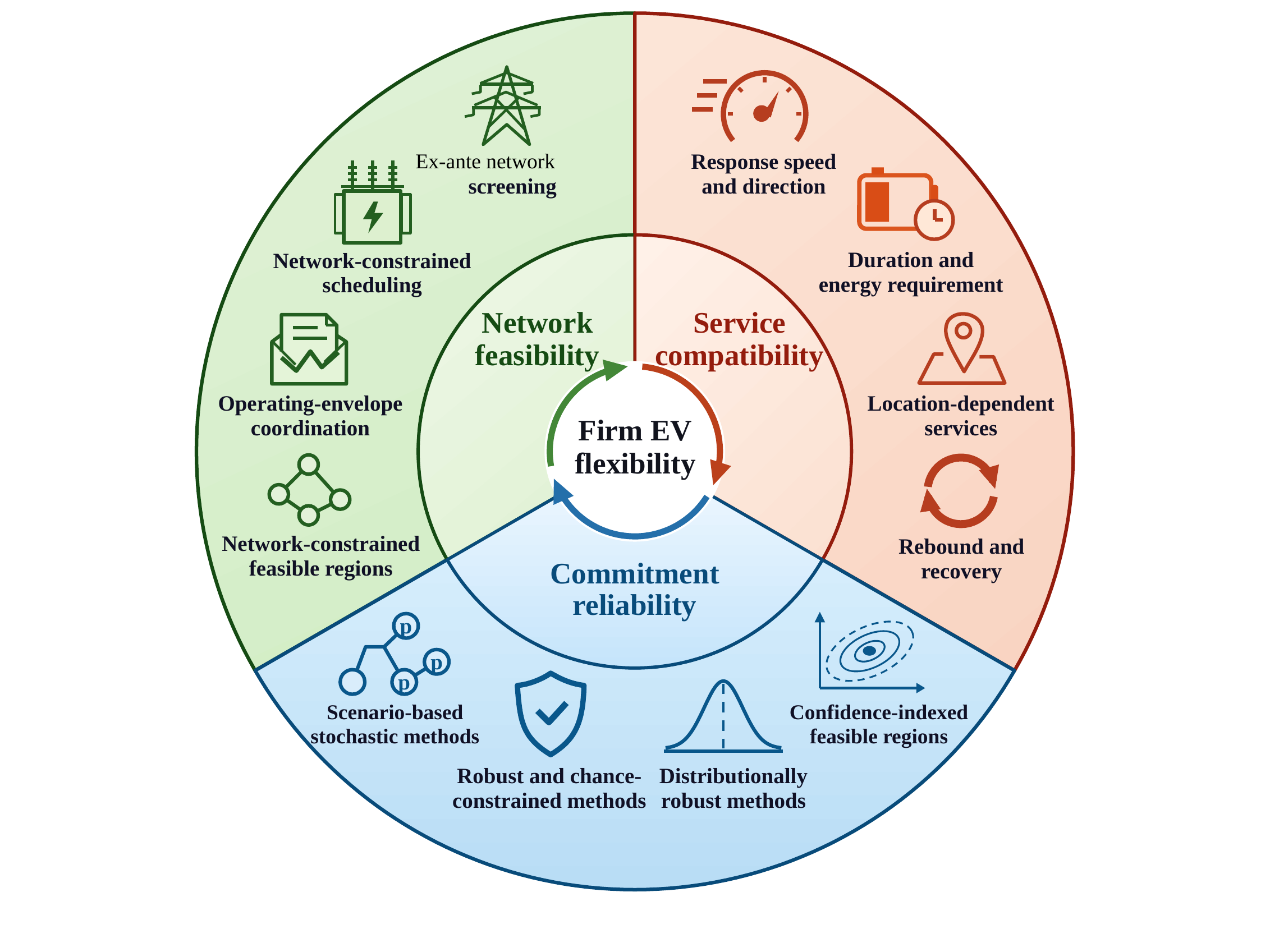}
\caption{Framework for establishing firm EV flexibility from aggregated fleet capability. Network feasibility determines whether flexibility can be delivered through the distribution grid, service compatibility determines whether it meets service-specific operational requirements, and commitment reliability determines whether it can be credibly committed under uncertainty and intertemporal coupling. The outer ring summarizes representative method families associated with each dimension.}
\label{fig:section3_framework}
\end{figure}

Figure~\ref{fig:section3_framework} summarizes the organization of this section. Aggregated EV flexibility becomes a firm operational resource only after three distinct filters are satisfied. \emph{Network feasibility} determines whether the flexibility exposed by an aggregator can be delivered through the distribution network without violating local electrical constraints. \emph{Service compatibility} determines whether the remaining capability satisfies the response speed, duration, energy, direction, and locational requirements of a specific grid service. \emph{Commitment reliability} then contracts the service-compatible capability further by accounting for uncertainty, intertemporal coupling, rebound, and non-delivery risk. Firm EV flexibility therefore represents the intersection of these three dimensions rather than any one of them considered in isolation.

\subsection{Spatially resolved network-constrained flexibility}
\label{subsec:network}

The distribution network is the physical interface through which most EV flexibility reaches the wider power system. This makes location inseparable from capability. Ten megawatts of controllable charging distributed across several lightly loaded feeders can have very different system consequences from the same 10~MW concentrated behind one transformer. Aggregate power is therefore not additive with respect to network feasibility: summing feasible vehicle or station schedules and then checking the network can produce a different result from enforcing network constraints before aggregation.

Unmanaged charging studies established the mechanism early. Coincident PHEV/EV charging can increase feeder peaks, worsen voltage profiles, raise losses, and accelerate distribution-equipment loading \cite{ClementNyns2010,Pieltain2011,Deilami2011,Muratori2018}. Early network-aware charging studies also showed that centralized or local coordination can explicitly respect voltage, power, and loss objectives rather than treating the distribution grid as an unconstrained connection point \cite{SortommeNetwork2011,SundstromBinding2012,Richardson2012}. Transformer aging provides a particularly clear example because thermal damage depends on both loading magnitude and time history; EV arbitrage that appears profitable at the energy price level can increase local asset cost if network constraints are ignored \cite{SarkerTransformer2017}. Conversely, coordinated charging can flatten peaks and mitigate these impacts, demonstrating that the same fleet can either consume or provide network flexibility depending on location and control. Recent network-aware formulations explicitly balance distribution-operator and EV-owner objectives \cite{WangYunqi2024}, while aggregator control designed around local transformer loading shows how charging flexibility can be used proactively to prevent overload rather than only assessed after violations occur \cite{Christensen2025}.

For an aggregator-side feasible region \(\Facc\), network deliverability can be expressed conceptually as a projection,
\begin{equation}
\Fnet(\bm\xi) = \operatorname{Proj}_{\bm p^{\mathrm{EV}}}
\left\{
(\bm p^{\mathrm{EV}},\bm x):
\bm p^{\mathrm{EV}}\in\Facc,
\;\mathcal N(\bm x,\bm p^{\mathrm{EV}},\bm\xi)\le 0
\right\},
\label{eq:network_projection}
\end{equation}
where \(\bm x\) denotes network states, \(\bm\xi\) contains exogenous demand and distributed-generation conditions, and \(\mathcal N\) represents voltage, thermal, power-flow, phase, transformer, or other security constraints. The projection is conditional on a specified realization of the exogenous conditions \(\bm\xi\), removes network states, and returns only EV trajectories that can be accommodated under that realization. When \(\bm\xi\) is uncertain, a robust intersection, a chance constraint, or another stated uncertainty treatment is needed to define a reliability-qualified network-feasible region; the projection alone does not imply robustness. In practice, the network model may range from linearized power flow and feeder capacity limits to unbalanced three-phase formulations. The appropriate fidelity depends on the location and service: phase imbalance and voltage can be decisive for residential charging, while aggregate transformer or feeder capacity may suffice in other settings. Related distribution-planning work has also used chance constraints to place phase-switch devices under PV uncertainty, illustrating how phase-level operating limits and uncertain distributed generation can jointly shape network decisions \cite{GuoPhaseSwitch2026}.

The network also changes the meaning of upward and downward flexibility. EV chargers may contribute reactive as well as active-power support, so a power-only flexibility description can miss voltage-support capability in feeders where converter kVA headroom is available \cite{Zecchino2018,KnezovicMarinelli2016}. Reducing charging at a constrained load pocket can relieve thermal loading, whereas increasing charging at the same node may have little downward-flexibility value if the feeder is already close to its limit. With high local PV output, the direction can reverse: additional charging may absorb export and mitigate overvoltage, while discharge can worsen reverse power flow. Thus \(\Fnet\) is state dependent and often asymmetric. Distribution locational prices and other local flexibility mechanisms attempt to expose this spatial marginal value to aggregators \cite{Jangid2024}. The key principle is that flexibility must be indexed by node or network zone before its physical contribution can be inferred.

The literature can be separated more usefully by \emph{where network feasibility enters the flexibility chain} than by the power-flow approximation used. Four families emerge.

\subsubsection{Ex-post network screening}
The earliest market- and fleet-centric studies commonly optimized charging or bidding first and assessed grid impacts afterwards. This architecture is useful for quantifying the \emph{network exposure} created by a proposed EV schedule, and impact studies established the importance of voltage, losses and transformer loading \cite{ClementNyns2010,Pieltain2011,Muratori2018,Visakh2023}. It cannot, however, establish deliverability ex ante: a schedule that is profitable for the aggregator may have to be curtailed after it has already been committed.

\subsubsection{Network-constrained scheduling and co-optimization}
A second family embeds network limits directly in charging, aggregator or DSO optimization. Coordinated-charging formulations enforce local electrical constraints while allocating vehicle demand \cite{Deilami2011,SortommeNetwork2011,RamosMunoz2016}; more recent work coordinates aggregate charge--discharge flexibility with explicit network models or jointly optimizes DSO and EV-aggregator decisions \cite{Hoque2023,Xiao2024,LuDISCO2021,WangYunqi2024}.  Refined three-phase formulations further show that orderly EV integration can be assessed jointly against transaction cost, power-quality, loss, and reserve objectives rather than only aggregate feeder loading \cite{HuangEI22024}. Network-constrained bidding extends the same idea into market decisions, so the offered quantity is selected with distribution feasibility already represented \cite{Moghaddam2018}. These models establish feasibility for the modeled network state, but often require the aggregator and DSO models to be solved in one tightly coupled problem.

\subsubsection{Operating-envelope interfaces}
A third family separates network and fleet optimization by letting the DSO publish time- and location-dependent operating bounds. Dynamic or augmented operating envelopes preserve a hard network-security layer while allowing aggregators to optimize privately inside the allocated region \cite{Fani2024,Hoque2026}. Dynamic active--reactive-power envelopes extend this concept beyond scalar active-power limits \cite{Gerdroodbari2022PQ}, while recent reviews synthesize implementation, uncertainty, interoperability and coordination challenges that determine whether operating envelopes can function as practical DSO interfaces \cite{LankeshwaraDOE2025,BarzegarDOE2026}. Their scope is therefore interface design rather than detailed fleet scheduling. The critical design choice is what the envelope bounds: net active power alone is compact, but it can become insufficient when reactive power, phase imbalance, uncertainty or intertemporal transformer limits determine feasibility.

\subsubsection{Network-constrained feasible regions}
The fourth family moves from point schedules or scalar limits to a set of network-admissible EV trajectories. Deliverable-energy-flexibility formulations project feeder constraints and uncertain background conditions onto an aggregator-facing capability \cite{Baharvandi2025}; recent polymatroidal work likewise investigates aggregate EV flexibility after network constraints are imposed \cite{MukhiNetwork2025}. This family is closest to the deliverability concept used here because it makes the network a \emph{resource-definition layer}: trajectories outside the region are removed before market commitment rather than curtailed afterwards.

\begin{table*}[t]
\centering
\caption{Classification of network treatments by the stage at which distribution feasibility is enforced.}
\label{tab:network_taxonomy}
\scriptsize
\begin{tabularx}{\textwidth}{>{\bfseries}p{2.8cm} p{3.0cm} X X X}
\toprule
Method family & Network role & Typical output & What it can establish & Main scope limitation \\
\midrule
Ex-post screening & check a fleet/market schedule after optimization & violations, loading, voltage, asset impact & network exposure of a proposed schedule & cannot guarantee an already committed quantity \\
Network-constrained scheduling & embed feeder limits in EV/DSO optimization & feasible schedule or bid & feasibility for the modeled network state & tight model/data coupling; compact external capability often absent \\
Operating envelope & DSO allocates admissible nodal/time bounds & power envelope or connection limit & security-preserving private optimization inside bounds & scalar envelopes may omit energy, phase or uncertainty coupling \\
Network-constrained feasible region & project network security into an aggregate capability set & nodal/time-coupled flexibility region & ex-ante set of network-deliverable trajectories & set construction and uncertainty propagation can be computationally demanding \\
\bottomrule
\end{tabularx}
\end{table*}

This classification clarifies why ex-post curtailment is not equivalent to ex-ante deliverability. If an aggregator sells 20~MW of reserve and the DSO later removes 5~MW to protect a transformer, the market observes non-performance even though the fleet itself contained enough vehicles. Methods in the last three families move the network boundary progressively earlier in the decision chain; only when the communicated quantity is already conditioned on feeder feasibility can network-caused shortfall be distinguished cleanly from user, forecast or control failure.

\subsection{Coordination across flexibility delivery interfaces}
\label{subsec:interfaces}

EV flexibility typically passes through a hierarchy of actors. Vehicles expose control to an aggregator; the aggregator represents a portfolio to the DSO or market; the DSO manages local security; and a transmission system operator (TSO), independent system operator (ISO), or market platform procures a system service. Deliverability therefore depends as much on \emph{information interfaces} as on optimization algorithms. If each layer receives an overly simplified representation from the layer below, feasibility can be lost even when every local model is internally correct.

A fully centralized model could in principle optimize all vehicle and network states jointly, but it requires extensive private data, communication, and computational coordination. Hierarchical architectures are more scalable: the aggregator retains vehicle detail, the DSO retains network detail, and the TSO receives a compact flexibility product. The engineering question is then what object should be exchanged. Candidate interface objects include time-varying power bounds, cumulative energy envelopes, virtual-battery parameters, nodal feasible regions, operating envelopes, price-responsive functions, and confidence-indexed bids. Each compresses the lower-level model differently. Hierarchical charging-control studies illustrate this principle by allowing vehicle-side controllers to translate trip, battery, and charger information into compact power-energy flexibility descriptions for a central coordinator \cite{Wu2019}.

\begin{figure}[t]
\centering
\includegraphics[width=0.98\columnwidth]{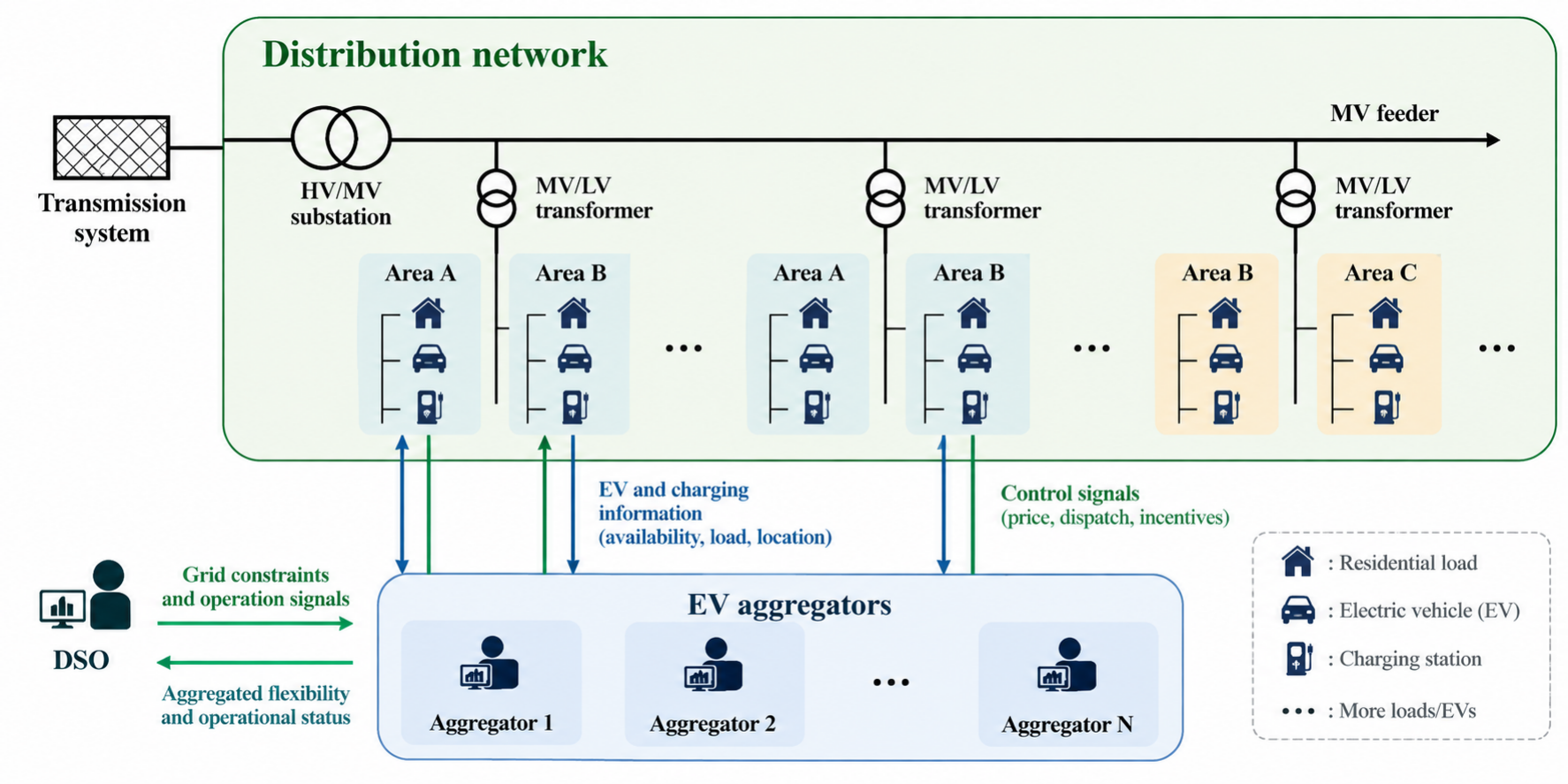}
\caption{Aggregator--DSO coordination and information interfaces for network-deliverable EV flexibility. Spatially distributed EV clusters are represented by aggregators and exposed to the DSO through compact flexibility information rather than full vehicle-level states. The DSO maps this capability against distribution-network constraints and communicates network-admissible limits or operating envelopes, while price, incentive, congestion, or dispatch signals coordinate the resulting response.}
\label{fig:network_interface}
\end{figure}

Figure~\ref{fig:network_interface} summarizes the aggregator--DSO coordination and information interface underlying network-deliverable EV flexibility. Distributed EV clusters are connected at different locations of the distribution network and can be managed by one or more aggregators. The aggregator does not need to expose individual vehicle states directly; instead, it communicates an abstracted flexibility description---for example, availability, location, power--energy bounds, or a feasible region---to the DSO. The DSO evaluates this capability against local network conditions and returns network constraints or an admissible operating region. Price, incentive, congestion, or dispatch signals can then coordinate the use of that capability while preserving the aggregator's internal control architecture.

The exchanged representation should satisfy at least three conditions. It should be \emph{sound}: trajectories inside the communicated region should be realizable by the underlying fleet and network. It should be \emph{informative}: excessive conservatism should not eliminate most economically usable flexibility. And it should be \emph{composable}: an upper-level operator should be able to combine multiple aggregators without reconstructing their private detailed models. These requirements explain the appeal of convex inner feasible regions and operating envelopes, but also why uncertainty and location must often be attached to them.

Coordination architectures can in turn be classified by the \emph{contract at the DSO--aggregator boundary}. In \emph{direct centralized coordination}, the DSO or a common optimizer receives sufficient fleet information to schedule EVs together with network constraints; this gives strong feasibility control but weak privacy and scalability. In \emph{envelope-based hierarchical coordination}, the DSO communicates admissible quantities and the aggregator disaggregates them internally, as in operating-envelope and DSO--EVA schemes \cite{Xiao2024,Hoque2026}. In \emph{transactive or iterative coordination}, prices, incentives, dual variables or response functions are exchanged until commercial and network objectives become mutually compatible. This family includes topology-aware phase-balancing games, cooperative DSO--EVA bargaining for three-phase unbalance mitigation, and DLMP-based congestion management in which spatial network losses and uncertain EV charging demand are reflected in differentiated signals \cite{HuangPhaseBalancing2024,HuangGNB2025,HuangDLMP2026}. Personalized network-aware price designs provide a related example in which the DSO steers charging behavior through a Stackelberg interaction rather than direct dispatch \cite{Cheng2025}. These architectures are not interchangeable: envelopes prioritize security, prices prioritize decentralized value discovery, and iterative methods trade communication/convergence burden for reduced information disclosure. Proactive distribution-grid service studies emphasize that such coordination also depends on technical and regulatory interfaces \cite{Knezovic2017}; hierarchical DSO--EVA control has been demonstrated for congestion relief and hosting-capacity enhancement \cite{GonzalezGarrido2024}. Microgrid formulations illustrate incentive-based coordination of demand-response and EV aggregators under participant uncertainty \cite{HarshDas2022}, while decentralized stochastic--robust schemes use decomposition to coordinate independent EV-aggregator and energy-hub decisions without requiring one monolithic optimization problem \cite{Najafi2021}.

Regulatory architecture adds another layer. FERC Order~2222, for example, requires regional market rules for distributed-energy-resource aggregation to address locational requirements, distribution factors and bidding parameters, information and data exchange, metering and telemetry, and coordination among aggregators, distribution utilities, and regional grid operators \cite{FERC2222}. These are precisely the interfaces through which deliverability must be preserved. A DER aggregation rule that permits market access without a credible distribution-feasibility process can move a constraint from the participation barrier into real-time non-performance rather than eliminating it.

A key design objective is therefore \emph{information sufficiency without information maximalism}. The TSO generally does not need each driver's departure time; the DSO may not need the aggregator's commercial objective; and the aggregator should not need full transmission-system data. What each actor does need is a representation that makes its own feasibility inference valid. This principle motivates research on network-preserving aggregation and standardized flexibility interfaces discussed in Section~\ref{sec:future}.

\subsection{Service-dependent operational requirements}
\label{subsec:services}

A network-feasible capability is still not a firm resource until it is matched to a service. Grid services differ in response time, activation frequency, duration, energy content, symmetry, location, telemetry, and acceptable non-delivery. EVs are attractive for fast services because power-electronic chargers can respond quickly, but their mobility-constrained energy state can become more important for sustained products. The same fleet can therefore be highly dependable for short regulation movements while being unsuitable for a four-hour capacity obligation.

Early V2G work distinguished services partly by the ratio of power value to energy throughput. Frequency regulation appeared attractive because the service can carry high power value while net energy exchange remains modest, whereas bulk energy arbitrage is more sensitive to efficiency and battery cycling \cite{KemptonTomic2005a,TomicKempton2007}. Subsequent aggregator models demonstrated regulation, reserve, energy and joint-product participation \cite{Han2010,Sortomme2012Bidding,BessaMatos2014,Sarker2016}. Reserve and frequency-control studies further show that usable service capacity depends on charger efficiency, SOC/travel constraints and the specific activation requirements of the product \cite{Thingvad2019,CaiMatsuhashi2022,deLaTorre2023}. For deliverability, however, the more revealing classification is by the \emph{dominant binding attribute}. \emph{Power-dominant fast services} such as regulation primarily consume response headroom and communication performance; \emph{energy--duration-dominant services} such as peak reduction or adequacy consume cumulative SOC slack over hours; and \emph{location-dominant services} such as feeder congestion relief derive value from where the response occurs. The same fleet can therefore occupy different method scopes: a compact power-bound model may be adequate for short regulation, while an energy-envelope or nodal feasible-region model is required for long-duration or local services.

\begin{table*}[t]
\centering
\caption{Service-specific attributes governing EV flexibility deliverability. Qualitative labels reflect typical engineering requirements and can vary by jurisdiction and product design.}
\label{tab:services}
\scriptsize
\begin{tabularx}{\textwidth}{>{\bfseries}p{2.45cm} p{1.8cm} p{1.75cm} p{1.8cm} p{1.8cm} X}
\toprule
Service & Response speed & Typical duration & Energy dependence & Locational sensitivity & Dominant deliverability concern \\
\midrule
Frequency regulation & very fast & seconds--minutes, repeated & low--moderate net energy & low--moderate & communication, bidirectional headroom, SOC neutrality, performance tracking \\
Operating reserve & fast & minutes--hours & moderate & moderate & availability during call, sustained power, post-event SOC \\
Congestion / local flexibility & seconds--hours & minutes--hours & moderate & \textbf{high} & feeder/node location, voltage/thermal limits, coincident local conditions \\
Peak reduction / load shifting & slow & hours & \textbf{high} & moderate--high & cumulative energy, departure requirements, rebound charging \\
Capacity / adequacy support & product dependent & multi-hour scarcity windows & \textbf{high} & moderate & coincidence with scarcity, firmness, seasonal mobility patterns, recovery \\
Emergency / restoration support & fast & uncertain & high and event dependent & \textbf{high} & charger availability, mobility, islanding/interconnection rules, residual SOC \\
\bottomrule
\end{tabularx}
\end{table*}

Table~\ref{tab:services} shows why service-independent flexibility valuation is misleading. Regulation emphasizes response accuracy and bidirectional headroom; local congestion management emphasizes location; peak reduction emphasizes cumulative energy and rebound; adequacy support emphasizes coincidence between EV availability and rare scarcity hours. V2G aggregators have also been considered in resilience-oriented operational frameworks \cite{HuangInsuranceV2G2026}. A flexible charging portfolio with large daily shiftable energy can still have low capacity value if vehicles are commonly away during system peaks. Conversely, a workplace fleet may have limited evening energy value but high daytime PV-absorption value. The relevant firm set should therefore be indexed by service \(s\), location \(n\), time \(t\), and reliability target \(\alpha\):
\begin{equation}
\Ffirm_{s,\alpha}(n,t)\subseteq \Fnet(n,t).
\label{eq:service_firm}
\end{equation}

This indexing also resolves a common ambiguity in the term ``flexibility potential.'' A study can accurately estimate a large aggregate feasible region without establishing that the region contains the trajectories required by a particular product. For example, symmetric regulation requires simultaneous upward and downward headroom around a baseline; a fleet near full charge may have strong upward flexibility through load reduction or discharge but limited downward headroom. Service mapping therefore converts a general feasible set into a qualified operating region rather than simply selecting an MW value from it.

\subsection{Credible flexibility commitment under uncertainty}
\label{subsec:commitment}

Most system services are committed before their exact activation is known. Day-ahead energy bids, reserve offers, and congestion products therefore require a quantity that remains feasible across uncertain vehicle states and service calls. Expected flexibility is not sufficient. If the predicted available response is \(\mathbb E[F_t]=20\)~MW, committing 20~MW can still create frequent shortfalls when the distribution is wide or skewed. A firm commitment can instead be defined by a reliability condition such as
\begin{equation}
\Pr\left(F^{\mathrm{available}}_{s,t}\ge F^{\mathrm{commit}}_{s,t}\right)\ge \alpha,
\label{eq:commit_prob}
\end{equation}
where \(\alpha\) reflects market penalties, operator reliability requirements, or aggregator risk preference.

Commitment models can be classified by the \emph{reliability statement attached to the bid}. \emph{Scenario-stochastic models} maximize expected profit (often with CVaR or imbalance cost) over sampled mobility, prices and reserve calls; representative formulations schedule energy and ancillary services jointly under uncertain vehicle availability, including explicitly risk-averse self-scheduling \cite{Alipour2017,Han2019Bidding,Sarker2016,HerreRiskAverse}. \emph{Robust models} guarantee feasibility over a prescribed uncertainty set and are appropriate when tail protection is more important than a precise probability model \cite{Baringo2017,Jimenez2021,Rezaei2020}; information-gap formulations provide a related robustness radius around nominal forecasts \cite{ZhaoIGDT2017}. \emph{Chance-constrained models} state an allowable probability of driver- or operation-related violation directly \cite{ZhangJointChance2024}. \emph{Distributionally robust models} protect against ambiguity in the estimated distribution itself, which is particularly relevant when historical mobility samples do not uniquely identify future behavior \cite{LiAmbig2025}. Finally, \emph{confidence-indexed feasible regions} move the probability statement from a private optimizer to the capability exposed upstream \cite{HuPGFR2026}. These families differ in mathematical machinery, but their engineering function is the same: convert \(\Fnet\) into a smaller commitment whose failure interpretation is explicit.

\begin{table*}[t]
\centering
\caption{Uncertainty-treatment families for converting network-feasible EV flexibility into firm operational commitment.}
\label{tab:commitment_taxonomy}
\scriptsize
\begin{tabularx}{\textwidth}{>{\bfseries}p{2.65cm} p{2.7cm} p{2.8cm} X X}
\toprule
Family & Uncertainty representation & Reliability statement & Main advantage & Main deliverability caveat \\
\midrule
Scenario stochastic / risk-averse & sampled scenarios and probabilities & expected performance, CVaR or penalized shortfall & represents correlated economic outcomes and recourse & reliability depends on scenario representativeness \\
Robust / information-gap & bounded uncertainty set or robustness radius & feasible for all modeled realizations & transparent worst-case protection without full distribution & can sacrifice substantial usable flexibility if set is broad \\
Chance constrained & estimated probability distribution & violation probability below a specified threshold & directly links bid to probabilistic reliability & calibration errors transfer directly to non-delivery risk \\
Distributionally robust & ambiguity set of plausible distributions & worst-case probability/expectation over ambiguity set & accounts for distribution estimation error & result depends on ambiguity-set construction and data regime \\
Confidence-indexed region & capability set parameterized by confidence & explicit MW/MWh capability at confidence level $\alpha$ & operator can choose volume--confidence trade-off & requires empirical calibration of the advertised confidence \\
\bottomrule
\end{tabularx}
\end{table*}

Recent probability-guaranteed feasible-region work makes the output of this process more transparent by providing feasible boundaries at different confidence levels rather than embedding uncertainty only inside a private optimizer \cite{HuPGFR2026}. For coordination, an upper-level operator can then select a confidence level appropriate to the service instead of receiving a deterministic envelope with unknown reliability. The concept also provides a common language for comparing aggregation methods: comparison should consider not only region size but also calibration of the claimed confidence under realized vehicle behavior.

Non-performance risk provides the economic counterpart. Wang et al. show that EV behavior and frequency-regulation signal uncertainty can cause an aggregator to fail to deliver promised regulation and face penalties; they reserve energy-storage capacity to reduce this risk \cite{WangRisk2025}. Robust frequency-regulation work also demonstrates that market and technical rules can be encoded as explicit constraints on V2G reserve provision rather than treated as an ex-post qualification check \cite{Lauinger2024}. An aggregator can manage delivery risk by underbidding expected capability, reserving complementary storage, diversifying fleets, purchasing flexibility from other resources, or dynamically updating commitments. Each action has a cost. The optimal firm quantity therefore depends on the loss associated with both sides of the trade-off: under-commitment leaves flexibility revenue unused, whereas over-commitment creates penalties and reliability consequences.

Delivery risk separates into \emph{forecast uncertainty} and \emph{structural uncertainty}. Forecast uncertainty reflects unknown future values of modeled states, such as departure time. Structural uncertainty arises when the model omits a mechanism, for example synchronized user response to a price event or a charger interoperability limitation. Raising \(\alpha\) in a chance constraint can control the former if the distribution is calibrated, but it does not repair the latter. This is one reason why field validation and interface-level uncertainty propagation are essential to dependable commitments.

\subsection{Intertemporal coupling and delivery risk}
\label{subsec:intertemporal}

EV flexibility is an energy-constrained and path-dependent resource. Delivering one service changes SOC and therefore changes the ability to deliver another service later. The operational value of a response cannot be assessed only at the activation instant. A 10~MW reduction in charging during a peak may create a later need to recharge the deferred energy; V2G discharge may reduce headroom for a subsequent reserve call or jeopardize departure energy; repeated regulation can create net energy drift if upward and downward activations are imbalanced. These effects create coupling across time and across markets.

The simplest energy-recovery relation is
\begin{equation}
\sum_{t\in\mathcal{T}} \Delta p_t\Delta t + E^{\mathrm{recovery}} \approx 0
\label{eq:recovery}
\end{equation}
for load shifting over a horizon when losses and mobility are omitted. The sign and timing of \(E^{\mathrm{recovery}}\) matter to the grid. A portfolio can reduce a system peak successfully but create a secondary synchronized peak when charging resumes. This is not only a modeling concern: a 2024 national-grid V2G demonstration reported vehicles discharging within seconds of a frequency contingency, but also observed some vehicles recommencing charging before the system had fully recovered \cite{Sturmberg2024}. Deliverability therefore requires that post-activation recovery be included in the resource trajectory rather than treated as an external consequence.

Cross-day coupling is a related market artifact. Day-ahead markets segment time into trading periods, while EV charging events can span those boundaries. If each day is optimized independently with an arbitrary terminal SOC, flexibility can be counted twice or lost artificially. The endpoint energy and power boundary approach proposed for cross-day EV aggregator bidding explicitly preserves interday coupling using large-scale residential charging records \cite{CrossDay2024}. Market horizons therefore should not sever physical energy continuity.

Multi-service participation intensifies this problem. An aggregator may simultaneously sell energy shifting, regulation, and reserve, but the same MW of charger headroom cannot always support each product independently. Combined bidding models therefore co-optimize services and preserve capacity or energy margins \cite{Sortomme2012Bidding,Sarker2016}. Deliverability-oriented co-optimization should additionally account for network location, uncertainty, and post-activation recovery. Otherwise, revenue stacking can become flexibility double counting.

Real-time control closes the final part of the operational loop. Forecast-based commitments need to be mapped into device commands while connection states, SOC estimates, and service signals evolve. Model-predictive or receding-horizon control can re-estimate available flexibility and redistribute response among vehicles, making the aggregate resource more robust to individual departures. Learning-based real-time flexibility estimators and temporal control methods further reduce reliance on static day-ahead regions \cite{LearningFlex2024,LvExecutable2026}. Their value, however, depends on maintaining hard mobility and network constraints during adaptation. A controller that tracks a market signal accurately by borrowing energy from vehicles that later miss departure targets has achieved dispatch performance but not deliverability.

The key result of this section is that \(\Ffirm\) is a service-specific, confidence-dependent, and intertemporally coupled subset of \(\Fnet\), whose size changes with network state, mobility forecasts, and prior activation. The market can only procure this resource effectively if qualification, bidding, measurement, and settlement are consistent with those characteristics.

\begin{table*}[t]
\centering
\caption{Representative studies illustrating the evolution from EV flexibility potential toward network-constrained and firm operational capability.}
\label{tab:network_studies}
\scriptsize
\begin{tabularx}{\textwidth}{>{\bfseries}p{2.7cm} p{2.25cm} p{2.1cm} p{2.15cm} p{2.0cm} X}
\toprule
Study & Flexibility representation & Network treatment & Uncertainty treatment & Service focus & Deliverability contribution / remaining limitation \\
\midrule
Clement-Nyns et al. \cite{ClementNyns2010} & charging schedules & residential distribution grid & scenario based & charging coordination & established feeder impacts and value of coordination; not an aggregate market resource model \\
Deilami et al. \cite{Deilami2011} & coordinated vehicle charging & voltage/loss-aware network control & limited & charging management & real-time network-aware coordination; no market firmness or delivery verification \\
Al Taha et al. \cite{AlTaha2025} & inner polytope of heterogeneous EVs & not embedded in full DN & deterministic set & market-compatible aggregate resource & conservative aggregate feasible set; location/network feasibility must be added downstream \\
Lu et al. \cite{LuDISCO2021} & EVA flexibility in DISCO operation & distribution operation model & distributionally robust & uncertainty mitigation & directly couples EVA with distribution operation; external market delivery remains outside scope \\
Huang et al. \cite{HuangDLMP2026} & EVA charging flexibility & loss-aware distribution-network model with DLMP & EV charging-demand uncertainty & congestion management & translates spatial network constraints into differentiated aggregator price signals; delivery remains simulation based \\
Baharvandi and Nguyen \cite{Baharvandi2025} & deliverable energy flexibility & explicit DN constraints & hybrid robust/stochastic load and PV & DSO-EVA energy flexibility & separates fleet potential from DSO-deliverable flexibility; numerical rather than field validation \\
Hu et al. \cite{HuPGFR2026} & probability-guaranteed feasible region & grid balancing interface & explicit confidence & balancing service & exposes confidence-dependent capability; calibration and cross-interface validation remain unresolved \\
Wang et al. \cite{WangRisk2025} & EV + storage regulation capacity & implicit through aggregator setting & EV and AGC uncertainty & frequency regulation & explicitly prices non-performance risk; network location and field delivery are not fully represented \\
Lv et al. \cite{LvExecutable2026} & executable temporal flexibility & coupled market constraints & dynamic/learning based & multi-market coordination & emphasizes executability under temporal coupling; requires broader network and empirical validation \\
\bottomrule
\end{tabularx}
\end{table*}

\section{Market Realization of Deliverable EV Flexibility}
\label{sec:market}

Operational firmness does not by itself create a market product. A market must specify who may participate, what quantity is being bought, how performance is measured, who bears the cost of non-delivery, and how delivered flexibility is settled. These rules determine whether a technically dependable EV resource can become an accountable commercial resource. The relevant transformation is therefore not merely from flexibility to revenue, but from \(\Ffirm\) to a qualified commitment, then to activation, verified response, and settlement. This section reviews that transformation and the extent to which field deployments have closed the gap between modeled and realized flexibility.

\begin{figure*}[t]
\centering
\includegraphics[width=\textwidth]{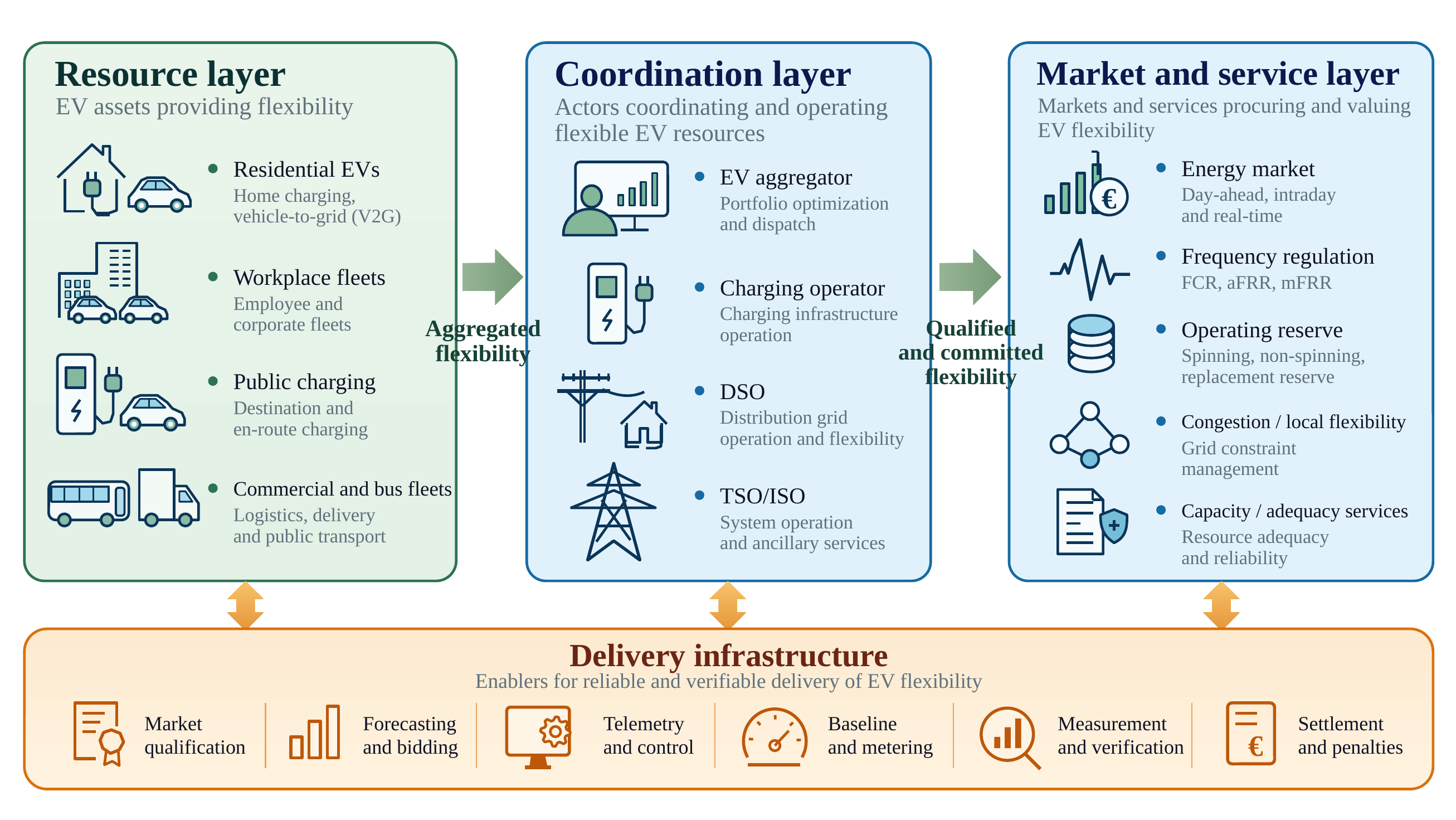}
\caption{Architecture for the market realization of deliverable EV flexibility. EV flexibility is transformed through three linked layers: a resource layer comprising residential, workplace, public-charging, and commercial EV assets; a coordination layer linking EV aggregators, charging operators, DSOs, and TSOs/ISOs; and a market and service layer in which energy, ancillary-service, local-flexibility, and adequacy products procure and value the resource. A parallel delivery infrastructure---covering qualification, forecasting and bidding, telemetry and control, baseline and metering, measurement and verification, and settlement and penalties---is required to convert firm flexibility into an accountable and verifiable market product.}
\label{fig:market_architecture}
\end{figure*}

Figure~\ref{fig:market_architecture} summarizes the architecture used in this section. Market realization is not achieved by bidding alone. It requires a layered transformation from EV resources, through aggregation and grid coordination, to market and service participation, while a parallel delivery infrastructure preserves qualification, controllability, observability, and accountability across the full chain. The resource layer determines where flexibility originates; the coordination layer determines how fleet capability is represented and committed across aggregators, charging operators, DSOs, and TSOs/ISOs; and the market and service layer determines how that capability is procured and valued. Qualification, forecasting and bidding, telemetry and control, baseline and metering, measurement and verification, and settlement and penalties act across these layers rather than as isolated downstream procedures.

\subsection{Market access and product qualification}
\label{subsec:qualification}

EV aggregators have historically faced participation barriers that were designed around conventional generators: minimum bid sizes, continuous telemetry, dispatchability requirements, metering standards, and product durations that small distributed resources could not meet individually. Aggregation addresses the scale problem, but qualification still determines which portion of firm fleet capability is marketable. A resource may be technically able to change power quickly yet remain ineligible because the charger, metering chain, aggregation architecture, or control interface does not satisfy market rules.

Foundational aggregator studies typically treated qualification as an exogenous rule set and optimized energy, regulation or reserve bids after access was assumed \cite{Vagropoulos2013,BessaMatos2013,BessaMatos2014,GonzalezVaya2015,Sarker2016}. For deliverability, qualification is better decomposed into four gates: \emph{resource eligibility} (aggregation size and resource type), \emph{locational eligibility} (whether the resource can be represented at the relevant network node or zone), \emph{technical qualification} (response speed, duration, communication and charger capability), and \emph{accountability qualification} (metering, telemetry and settlement data). A fleet that passes one gate need not pass the others. FERC Order~2222 illustrates this layered structure by requiring U.S. regional market rules to address aggregation size, locational requirements, distribution factors, bidding parameters, information exchange, metering, telemetry and utility--market coordination \cite{FERC2222}. These rules determine which parts of \(\Ffirm\) can become auditable market products.

Interoperability standards influence the same boundary from the device side. ISO~15118-20 supports communication for bidirectional power transfer between EVs and charging infrastructure \cite{ISO1511820}. UL~9741 specifies safety requirements for off-board EV power-export equipment, including bidirectional configurations that can operate in parallel with the grid \cite{UL9741}. IEEE~3334-2026 provides a recommended practice for market-based EV-grid integration and emphasizes real-time measurement in V2G settlement \cite{IEEE3334}. These standards reduce interface ambiguity, but implementation remains heterogeneous across vehicle models, chargers, aggregators, and utilities. The IEA notes that current V2G offers still depend on specific compatible vehicle-charger combinations and that interoperability remains a deployment constraint \cite{IEAV2G2026}. Thus technical capability is constrained by an ecosystem compatibility set, not only by the battery.

Qualification can be represented as a mapping
\begin{equation}
\mathcal{Q}_m: \Ffirm_{s,\alpha}\rightarrow\mathcal{F}^{\mathrm{qualified}}_m,
\label{eq:qualification}
\end{equation}
where market or program \(m\) imposes rules on bid size, response time, duration, location, telemetry, availability windows, and performance. The same fleet can therefore qualify for one product but not another even when its physical flexibility is unchanged. This market-specific mapping is a fourth reason that nominal MW is a poor universal descriptor.

Product design can either reveal or hide flexibility quality. A simple capacity product rewards available MW over an interval; a regulation product may additionally score response speed and accuracy; a local flexibility product attaches location; a capacity or adequacy product requires coincidence with scarcity periods and sustained energy. If product definitions are poorly aligned with EV characteristics, technically usable flexibility can be excluded while low-firmness capacity is over-credited. Qualification should therefore be understood as a resource-definition process, not only an administrative barrier.

\subsection{Market commitment and delivery-risk allocation}
\label{subsec:riskallocation}

Once qualified, market models can be separated by \emph{what commercial coupling the aggregator internalizes}. This axis is more informative for deliverability than a classification by optimization algorithm because it identifies which competing uses of the same power--energy headroom are represented and which are left outside the decision boundary.

\subsubsection{Single-market price-taking models}

Single-market models treat prices and service rules as exogenous and optimize charging, discharging, or a bid for one market. Early price-taking work optimized EV charging and discharging against electricity prices \cite{RoteringIlic2011}; Vagropoulos and Bakirtzis optimized aggregator bidding in electricity markets, while Bessa and Matos formulated EV participation in a manual reserve market \cite{Vagropoulos2013,BessaMatos2013}. These models isolate the value and scheduling consequence of a single product and remain useful when one service dominates revenue. Their scope boundary is equally clear: competition with other services, DSO curtailment, and cross-market energy obligations are external. A schedule can therefore be optimal for the modeled market while consuming headroom that would be required elsewhere.

\subsubsection{Multi-market co-optimization models}

Multi-market formulations make the opportunity cost of shared SOC and charger capacity endogenous. Sortomme and El-Sharkawi jointly scheduled energy and ancillary services, and Sarker et al. co-optimized day-ahead energy and reserve participation; stochastic extensions add uncertain vehicle states and market outcomes \cite{Sortomme2012Bidding,Sortomme2012Scheduling,Sarker2016,Alipour2017}. Their main contribution to deliverability is prevention of simple capacity double counting: a MW reserved for one product cannot simultaneously be sold as unconstrained capacity to another. The remaining boundary is institutional as well as physical. Separate DSO and TSO platforms, different gate closures, and incompatible settlement rules can still create commitments that a single centralized co-optimization model assumes away.

\subsubsection{Risk-aware and strategic bidding models}

Risk-aware models add uncertainty in prices, mobility, reserve activation, imbalance settlement, or penalties to the commitment decision. Day-ahead bidding formulations with multiple aggregator operating modes provide an explicit example in which electricity-market and EV-charging uncertainty are represented jointly \cite{Zheng2020Bidding}. Gonzalez Vaya and Andersson modeled day-ahead bidding under uncertainty; Baringo and S{\'a}nchez Amaro combined stochastic and robust optimization; Han et al. represented uncertainty in reserve-market bidding; and Zheng et al. made the trade-off between expected revenue and price-volatility risk explicit \cite{GonzalezVaya2015,Baringo2017,Han2019Bidding,ZhengRisk2023}. Strategic and game-theoretic formulations further endogenize interactions with other actors or network constraints; Moghaddam and Akbari, for example, coupled a network-constrained aggregator bid with stochastic/robust game-theoretic decision making \cite{Moghaddam2018}. Price-setting and charging-navigation models provide a complementary form of strategic coupling: time-of-use prices can alter charging time, energy, station, and route choice, including when charging decisions are linked explicitly to a coupled power--transport network \cite{HuangNavigation2022,HuangPESGM2024}. These models quantify commitment risk more directly than price-taking formulations, but their credibility depends on whether the assumed uncertainty model includes the physical causes of non-delivery identified in Sections~\ref{sec:characterization} and~\ref{sec:deliverability}.

\subsubsection{Local flexibility procurement models}

Local flexibility markets attach network location to the service and procure response for congestion, voltage, or capacity relief. The broader local-flexibility literature distinguishes market clearing, bilateral procurement, and price-based coordination architectures \cite{Jin2020LFM}; recent capacity-buyback designs make the DSO's local need and consumer flexibility offer part of the same transaction \cite{Ziras2025}. For EV aggregators, this family resolves a limitation of system-wide price-taking models: two equal MW offers at different feeders need not have equal network value. Its scope boundary shifts upstream, however, because a locally accepted offer may conflict with wholesale energy or ancillary-service commitments unless positions and network constraints are coordinated across platforms.

\begin{table*}[t]
\centering
\caption{Market-model families classified by the commercial coupling represented in the EV aggregator problem.}
\label{tab:market_taxonomy}
\scriptsize
\begin{tabularx}{\textwidth}{>{\bfseries}p{2.75cm} p{3.0cm} p{2.7cm} X X}
\toprule
Market-model family & Endogenous decision boundary & Typical services & Main insight enabled & Deliverability element commonly omitted \\
\midrule
Single-market price taking & fleet schedule/bid under exogenous price & energy, reserve or regulation separately & isolated service value and optimal charging response & cross-service competition, local network and settlement risk \\
Multi-market co-optimization & allocation of shared power/energy headroom across products & energy + reserve/regulation, sequential markets & opportunity cost and prevention of flexibility double counting & DSO constraints and cross-platform position coordination \\
Risk-aware / strategic bidding & commitment plus uncertainty, penalties or strategic interaction & day-ahead, reserve, regulation & trade-off between expected revenue and non-delivery/price risk & empirical calibration of behavioral and operational risk \\
Local flexibility procurement & locational offer and DSO/aggregator interaction & congestion, voltage, capacity relief & spatial value and distribution-level procurement & interoperability with wholesale commitments and common settlement \\
\bottomrule
\end{tabularx}
\end{table*}

Intraday re-optimization and cross-day energy coupling bridge these categories by updating commitments as fleet states evolve and preserving energy continuity across market horizons \cite{Chemudupaty2025,CrossDay2024}.

A deliverability perspective adds an explicit question: \emph{who bears the loss when the committed response cannot be delivered?} The immediate market consequence may be imbalance settlement, a performance penalty, loss of capacity payment, or disqualification. But the physical cause can lie with different actors. A user may leave unexpectedly; an aggregator may overbid; a charger or communication link may fail; a DSO may curtail the response to protect the network; or a market activation may be more energy intensive than forecast. Treating all shortfalls as an aggregator forecasting error can distort incentives because the party able to mitigate the cause may not bear the cost.

The aggregator's expected profit can be represented schematically as
\begin{equation}
\Pi = R^{\mathrm{energy}}+R^{\mathrm{service}}-C^{\mathrm{energy}}-C^{\mathrm{user}}-C^{\mathrm{deg}}
-C^{\mathrm{imb}}-C^{\mathrm{nonperf}},
\label{eq:profit}
\end{equation}
where the last two terms monetize deviations and failure to meet service requirements. Risk-averse frequency-regulation work demonstrates how reserving complementary storage capacity can reduce non-performance risk caused by EV behavior and regulation-signal uncertainty \cite{WangRisk2025}. Non-delivery can also be managed through conservative bids, user contracts, portfolio diversification, insurance-like guarantees, backup storage, intraday recourse, or penalties that discourage overcommitment. Broader power-system insurance research examines how residual physical risks can be translated into insurable losses and linked to planning and operational decisions, providing a system-level context for insurance-based treatment of delivery risk \cite{HuangInsuranceReview2026,HuangInsuranceV2G2026}.

The economically efficient allocation of this risk depends on observability and control. Users should not necessarily bear network-curtailment risk that they cannot observe; DSOs should not be responsible for undeclared early departures; aggregators should not be rewarded for nominal flexibility that systematically fails. Coordination-and-payment studies already show that the payment mechanism changes both aggregator incentives and the distribution of surplus among vehicle owners, making contract design part of resource formation rather than a neutral transfer \cite{PerezDiaz2018}. Contracts can assign minimum availability, departure energy, or override rights to users and translate those obligations into the risk margin used for market bids. Aggregator business-model reviews show that revenue stacking is only bankable when customer value, market revenue, charging service, and operational risk are jointly viable \cite{Anggraini2025,Afentoulis2022}. Deliverability therefore links market design to the micro-contracts through which aggregators acquire control.

Competition between services creates another risk-allocation problem: double commitment. If the same charger headroom is sold simultaneously into regulation and local congestion relief without co-optimization, both products may be feasible individually but not jointly. Multi-market models address this by reserving power and energy across services \cite{Sarker2016}. The challenge becomes greater when one product is procured by a TSO and another by a DSO because separate platforms may not share positions in real time. Cross-platform coordination and standardized resource identifiers are therefore part of deliverability even though they sit outside the battery model.

\subsection{Measurement and verification of delivered flexibility}
\label{subsec:mv}

A flexibility product is incomplete until delivery can be observed against a credible counterfactual. For direct V2G power export, gross export may be metered relatively clearly, although the counterfactual charging state can still affect net system contribution. For managed charging, the service is often a reduction or shift relative to what charging would otherwise have been. The measured response is therefore commonly represented as
\begin{equation}
F_t^{\mathrm{real}} = p_t^{\mathrm{base}}-p_t^{\mathrm{meas}}
\label{eq:mv}
\end{equation}
for an upward demand-response interpretation, with sign conventions adjusted for other services. The difficulty is that \(p_t^{\mathrm{base}}\) is unobservable: once a vehicle responds, the charging trajectory without response cannot be observed simultaneously.

Baseline error can therefore create both false delivery and false non-delivery. The baseline literature can be separated into three counterfactual constructions. \emph{Historical baselines} infer no-event charging from previous comparable days or sessions; they are simple and auditable but vulnerable to EV-specific nonstationarity. \emph{Schedule-based baselines} use an accepted charging schedule or device commitment as the reference and are natural when the market already settles deviations from schedules. \emph{Model-based baselines} estimate the counterfactual from covariates, control groups or statistical/ML prediction and can adapt to heterogeneity, at the cost of model risk. Afentoulis and Vagropoulos show specifically that conventional demand-response baseline designs can create problematic incentives for independently aggregated EV charging \cite{Afentoulis2025}. Sobhy et al. provide a complementary empirical example in which a CatBoost counterfactual was used to estimate station-level demand-response effects across hundreds of charging stations \cite{Sobhy2025}. The appropriate baseline is therefore not an accounting afterthought; it determines what ``realized flexibility'' means economically.

High-frequency ancillary services introduce an additional distinction between \emph{capacity availability} and \emph{tracking performance}. An aggregator can reserve 5~MW but fail to follow the requested trajectory because communication latency, charger resolution, SOC constraints or vehicle disconnection disrupt response. Performance-based settlement therefore evaluates the trajectory rather than paying only for reserved MW; Ko et al. explicitly formulated frequency-regulation settlement for EV aggregators around measured performance \cite{Ko2018}. Field validation supports this distinction. Centralized primary-frequency control has been demonstrated with series-produced EVs \cite{Marinelli2016}, while PJM and the Danish Parker project moved V2G from optimized schedules toward measured market-service response \cite{KemptonPJM2008,Andersen2019Parker}. Parker used commercial Nissan vehicles, bidirectional chargers and an aggregation platform, updating available capacity from plug-in status, planned trips and SOC. These demonstrations validate the charger--communication--control chain, not merely the existence of battery headroom.

Measurement and verification also interact with aggregation granularity. Device-level metering provides high visibility but increases data, privacy, and communication burden. Point-of-connection metering is simpler but may combine EV response with building load or local generation. Submetering, charger telemetry, and aggregator state estimation can separate these contributions but require standardized data quality. IEEE~3334-2026 explicitly emphasizes real-time measurement for V2G market settlement, reflecting the transition from conceptual V2G value to accountable transactions \cite{IEEE3334}.

The central principle is that the realized response, \(\bm p^{\mathrm{real}}\), is an empirical object. An optimization model can certify ex-ante feasibility but cannot by itself establish ex-post delivery. For critical review, field performance should therefore be treated as a separate evidence level rather than as an illustration of simulation results.

\subsection{Valuation and settlement of flexibility quality}
\label{subsec:valuation}

Traditional market models often value flexibility as price times MW or MWh. This is necessary but insufficient because two equal MW offers can differ materially in duration, response, location, confidence, and recovery burden. A more general value relation is
\begin{equation}
V^{\mathrm{flex}} = f(P,E,D,\tau,n,\alpha,T^{\mathrm{avail}},C^{\mathrm{recovery}}),
\label{eq:value}
\end{equation}
where \(D\) denotes duration, \(\tau\) response time, \(n\) location, \(\alpha\) confidence, and \(T^{\mathrm{avail}}\) the availability window. The final term represents the fact that some responses require later recharge that can shift cost or congestion rather than eliminate it.

Different market mechanisms already price subsets of these attributes. Regulation performance payments reward tracking quality \cite{Ko2018}; local flexibility markets attach value to distribution location and network need \cite{Jin2020LFM,Ziras2025}; reserve products specify response and duration; capacity programs credit availability during scarcity. The unresolved issue is how these attributes should be combined for highly distributed, mobile resources whose quality changes over time. A fixed derating factor can translate nominal EV capacity into accredited capacity, but it may not reflect seasonal travel patterns, changing charging infrastructure, or correlations between grid stress and vehicle availability. Similarly, a uniform local flexibility payment can misprice resources with different confidence or rebound characteristics.

Value stacking creates both opportunity and accounting difficulty. EV flexibility can avoid energy purchases, earn ancillary-service revenue, defer network reinforcement, and potentially contribute to adequacy. Industrial V2G studies additionally show that the value assigned to flexibility can depend on compensating vehicle owners for service-induced battery degradation rather than treating degradation as a hidden fleet cost \cite{Leippi2024}. These values are not always additive because the same power-energy headroom cannot be sold twice and because using flexibility for one purpose changes future availability. Business-model assessment should therefore distinguish \emph{gross value streams} from \emph{jointly deliverable revenue}. Reviews of charging business models under grid constraints emphasize that technical flexibility, network value, customer proposition, and market access must be aligned for scalable commercialization \cite{Anggraini2025}.

Settlement rules can strengthen this alignment by rewarding quality rather than nominal capacity alone. In principle, a settlement function could combine delivered energy or capacity with a performance multiplier that reflects response accuracy, duration, location, and availability. Confidence itself is not directly observable ex post, but repeated delivery statistics can be used to calibrate resource accreditation. This suggests a progression from one-off MW qualification toward ongoing performance-based certification, developed further in Section~\ref{sec:future}.

\subsection{Evidence from field demonstrations and commercial deployment}
\label{subsec:field}

Evidence of deliverability should be classified by \emph{how many links of the delivery chain are actually observed}. Five levels are useful: (i) synthetic simulation, where fleet states and response are generated by the model; (ii) historical-data backtesting, where real charging states are replayed but control and market response remain simulated; (iii) hardware/laboratory validation, where chargers and controllers are physical but users/network conditions are controlled; (iv) field trials, where real vehicles, users and grid interfaces respond to an actual or trial service; and (v) repeated market-qualified or commercial operation, where qualification, activation, measurement and settlement recur under normal operating rules. These levels should not be treated as a simple quality ranking---simulation can test rare conditions that trials cannot---but they support different claims. Only the last two directly test whether a modeled commitment survives the physical and institutional interfaces that define the realized response \(\bm p^{\mathrm{real}}\).

Early field demonstrations established that physical EV fleets could track regulation signals. The University of Delaware/PJM project demonstrated V2G frequency-regulation concepts using grid-connected vehicles and market signals \cite{KemptonPJM2008}. The Los Angeles Air Force Base demonstration connected day-ahead ancillary-service optimization to a real V2G fleet, exposing how vehicle availability and operational constraints affect market scheduling \cite{DeForest2018}. The Parker project in Denmark subsequently integrated commercial EVs, bidirectional chargers, an aggregator platform and frequency containment reserve, demonstrating second-scale dispatch and fleet-capacity management under service requirements \cite{Andersen2019Parker}. More recently, an Australian national-grid event provided direct contingency evidence: a V2G fleet began discharging within seconds, while the subsequent return to charging also revealed the importance of recovery control \cite{Sturmberg2024}. In the United Kingdom, the Electric Nation V2G trial recruited approximately 100 Nissan EV drivers to test domestic bidirectional charging and help distribution network operators understand how residential V2G could interact with local networks \cite{ElectricNation}. These projects expose device compatibility, communication, user acceptance, connection processes, and operational frictions that simplified optimization models do not represent fully.

Unidirectional smart-charging trials provide equally relevant evidence because substantial flexibility is available without bidirectional export. Large-scale smart-charging demonstrations have shown that flexible charging can be implemented across substantial user populations rather than only in laboratory or small-fleet settings \cite{Bons2021}. The My Electric Avenue project tested direct control of clustered EV charging on distribution networks and showed that active management can defer reinforcement under high EV penetration \cite{CrossHartshorn2016,Saunders2015}. Real-network studies using trial data demonstrate how charging diversity and local network characteristics determine practical impacts \cite{Dixon2019}. Large observational datasets add a different kind of evidence: workplace charging records distinguish casual from habitual users \cite{Asensio2021}, and recent station-level demand-response data show that realized load reduction varies strongly with occupancy, hour, season and whether control is automated \cite{Sobhy2025}. These studies reinforce the deliverability thesis: the value of flexibility is highly context dependent and becomes most credible when the same control action is evaluated against real network and user states.

The commercialization gap remains substantial. The IEA's 2026 assessment identifies a growing set of V2G pilots and early commercial offers, but also notes that compatible vehicles, bidirectional chargers, standards implementation, regulatory approval, and business models remain uneven across markets \cite{IEAV2G2026}. Commercial operation therefore depends on a chain of complementary assets and permissions rather than on EV battery capability alone. The recent IEEE~3334-2026 recommended practice is a sign that the market interface is maturing, but standards do not automatically provide bankable revenue or verified availability \cite{IEEE3334}.

Table~\ref{tab:market_studies} summarizes representative market and deployment studies according to the delivery chain. A recurring pattern is visible. Foundational bidding research is strong on optimization and expected economics but often weak on distribution-network representation and field validation. Trial research is strong on device-level delivery and user interaction but occurs at smaller scale and under specific vehicle-charger-market combinations. Recent studies are beginning to connect these ends by using large real charging datasets, explicit non-performance risk, robust disaggregation, and market-compatible aggregate regions \cite{Dong2025,ParkRobustVB2026,WangRisk2025}. Data-driven demand-response aggregation using operational records from hundreds of public charging stations also shows how resource quality can be inferred when the aggregator does not directly control or observe individual users \cite{Cho2026}. Further progress requires end-to-end evidence that a flexibility quantity remains meaningful as it passes through every interface.

\begin{table*}[t]
\centering
\caption{Representative evidence on market participation and realized EV flexibility.}
\label{tab:market_studies}
\scriptsize
\begin{tabularx}{\textwidth}{>{\bfseries}p{2.6cm} p{2.1cm} p{2.1cm} p{2.1cm} p{2.1cm} X}
\toprule
Study / program & Market or service & EV/fleet evidence & Network representation & Delivery evidence & Critical interpretation \\
\midrule
Sortomme and El-Sharkawi \cite{Sortomme2012Bidding,Sortomme2012Scheduling} & energy + ancillary services & modeled fleet & simplified / external & synthetic simulation & established multi-product value; network and ex-post delivery assumed \\
Baringo and S{\'a}nchez Amaro \cite{Baringo2017} & day-ahead bidding & modeled aggregator & external & stochastic/robust simulation & makes bid conservatism endogenous; calibration and physical delivery remain modeled \\
Moghaddam and Akbari \cite{Moghaddam2018} & network-constrained bidding & modeled aggregator & explicit distribution constraint & game/stochastic-robust simulation & links bid strategy with network feasibility; no field delivery \\
Ko et al. \cite{Ko2018} & frequency regulation settlement & modeled/measured response logic & external & performance-based settlement model & separates reserved capacity from tracking quality \\
LA Air Force Base \cite{DeForest2018} & ancillary services & physical V2G fleet + operational data & site/interconnection constraints & field demonstration + scheduling & connects market scheduling to demonstration fleet; site specific \\
Parker project \cite{Andersen2019Parker} & frequency containment reserve & commercial EVs + bidirectional chargers & practical connection process & field operation & demonstrates vehicle--charger--aggregator--service chain \\
Australian REVS event \cite{Sturmberg2024} & contingency response & physical fleet & national-grid event & observed real event & shows fast delivery and recovery-control failure mode in same event \\
Park et al. \cite{ParkRobustVB2026} & day-ahead + real-time markets & eight months of real charging data & aggregate market model & historical + operational validation & robust disaggregation is tested; broader DSO--settlement chain remains outside scope \\
\bottomrule
\end{tabularx}
\end{table*}

\section{Critical Challenges in Establishing Deliverable EV Flexibility}
\label{sec:challenges}

The preceding literature demonstrates that every individual stage of EV flexibility provision has advanced substantially. Vehicle constraints can be represented at high resolution, aggregate feasible regions can be constructed, network-aware schedules can be optimized, uncertainty can be included in bids, and V2G response has been demonstrated in the field. The central weakness is not the absence of sophisticated methods at any single stage. It is the loss of consistency when flexibility moves between stages. Five structural failure modes recur across the literature.

\subsection{Information loss through flexibility aggregation}

Aggregation necessarily removes lower-level detail, but current models do not always distinguish dispensable information from information required for downstream feasibility. Equivalent batteries may preserve total power and energy while suppressing departure heterogeneity; temporal envelopes may suppress location; market-facing capacity bids may suppress asymmetry and recovery requirements. The consequence is a representation that is internally convenient but externally ambiguous: an upper-level optimizer can select a point that appears feasible in the aggregate model while no network-safe or vehicle-level disaggregation exists. The central issue is \emph{interface sufficiency}: aggregation may optimize compression for computational tractability without preserving the information required for feasibility assessment at the next layer. Inner-region, robust-disaggregation, and network-constrained aggregation studies each address part of this failure mode, but at different interfaces \cite{AlTaha2025,ParkRobustVB2026,MukhiNetwork2025}.

\subsection{Inconsistent uncertainty propagation across system interfaces}

Uncertainty is often modeled carefully at the layer where it originates and then converted to a deterministic quantity before the next layer. Arrival and departure distributions may be represented in the aggregator model, which exports a deterministic power envelope to the DSO; the DSO may optimize that envelope under load uncertainty and export a deterministic MW capability to the market; the market then treats the quantity as firm. Mathematically, uncertainty disappears at each interface even though its physical cause persists. The opposite error is possible when independent worst-case margins are stacked across layers, producing excessive conservatism. Existing studies rarely propagate a calibrated confidence statement from mobility through network feasibility to market commitment and realized delivery. Probability-guaranteed regions, distributionally robust scheduling, and explicit non-performance-risk models expose different pieces of this problem \cite{HuPGFR2026,LiAmbig2025,WangRisk2025}, but their probability or risk statements are not yet carried through the full chain. As a result, ``95\% available'' can mean different things in different models and cannot yet serve as a standardized resource attribute.

\subsection{Fragmented representation across mobility, network, and market models}

Research depth is uneven across interfaces. Mobility studies can represent detailed trip chains but use simplified grids; distribution studies can resolve voltages and phases but model EVs as ideal flexible batteries; market studies can represent bidding, prices, and penalties in detail while treating distribution feasibility as exogenous. Each simplification is defensible for a local research question, but a deliverability claim becomes weak when it requires mechanisms that were assumed away. The recurring pattern is that \emph{deliverability is demonstrated at one interface while assumed at another}. This fragmentation also makes results difficult to compare because two studies reporting identical MW flexibility may have conditioned on very different mobility, network, service, and risk assumptions. Recent network-deliverable, network-constrained bidding, and executable-market formulations narrow individual gaps \cite{Baharvandi2025,Moghaddam2018,LvExecutable2026}. Coupled power--transport studies close another part of the gap by jointly representing EV routing, charging and multi-service decisions \cite{WangQiu2023Routing,QiuWang2022Multiservice}, and recent reviews systematize coordination and optimization across power--transportation systems \cite{Yang2025PTN}. Even these advances, however, rarely observe the full path from mobility through distribution feasibility, market qualification, activation and settlement.

\subsection{Limited validation of committed and realized flexibility}

Validation commonly stops before the quantity of greatest operational interest. Aggregation studies compare approximate and exact feasible regions; optimization studies report cost, revenue, and constraint satisfaction; forecasting studies report prediction error. Fewer studies evaluate the entire sequence
\begin{equation}
F^{\mathrm{forecast}}\rightarrow F^{\mathrm{commit}}\rightarrow F^{\mathrm{dispatch}}\rightarrow F^{\mathrm{real}}.
\label{eq:validation_chain}
\end{equation}
Here, the four quantities denote the same service product at successive stages and must be evaluated over a common delivery interval, location, direction, and measurement basis. The scalar \(F^{\mathrm{real}}\) records the quantity measured for an activation. In the set-based framework, the collection of verified, service-compliant response trajectories forms \(\Freal\), which is contained in \(\Ffirm\) when both are expressed on the same basis; individual measured trajectories are represented by \(\bm p^{\mathrm{real}}\). Field trials provide direct delivery evidence but are often limited to specific vehicles, chargers, markets, and sample sizes \cite{DeForest2018,Andersen2019Parker,Sturmberg2024,ElectricNation}. Large historical charging datasets improve behavioral realism but do not reproduce real-time control, communication failure, network intervention, or settlement \cite{LiFlex2025,Dong2025,Cho2026}. Consequently, much of the literature establishes \emph{model-feasible} capability, while empirical evidence of end-to-end delivery remains less extensive. This evidence gap limits confidence in reported flexibility volumes and complicates the calibration of non-delivery risk for commercial contracts.

\subsection{Misalignment between flexibility quality and market products}

Market products still tend to express capability through a small number of quantities such as MW, MWh, response time, or an availability window. EV flexibility, however, is differentiated by location, confidence, duration, asymmetry, mobility correlation, and recovery burden. When these attributes are not reflected in qualification or settlement, high-quality flexibility can be under-rewarded and low-firmness capacity can be over-credited. The mismatch is most consequential for revenue stacking and adequacy applications because the same nominal resource can have very different probabilities of availability during scarcity. The resulting economic signal does not consistently reward the engineering properties that make flexibility dependable, weakening incentives for aggregators to invest in better forecasting, network coordination, telemetry, or backup capacity. Market-access rules, performance-based settlement, local-flexibility design, and emerging V2G standards each encode subsets of these attributes \cite{FERC2222,Ko2018,Jin2020LFM,IEEE3334}, but a common quality representation is still absent.

\section{Future Directions toward Dependable EV Flexibility Resources}
\label{sec:future}

Future research should shift from maximizing nominal flexibility toward building resources whose capability remains meaningful across engineering interfaces. This requires more than higher-resolution models. Each research direction below responds to a specific failure mechanism identified in Section~\ref{sec:challenges} and should be evaluated using delivery-oriented criteria. Related adaptive-operation, climate-informed planning, and long-horizon resilience studies provide broader system-level context for evolving resource conditions and non-stationary system risks \cite{GuClimateReview2026,GuClimatePlanning2026,Ruan2026LongHorizon,GuRiskCalibrated2027}.

\subsection{Information-preserving flexibility aggregation}

The next generation of aggregation methods should optimize not only approximation error and computation time but also \emph{downstream information sufficiency}. The research question is which minimal states must be retained so that a DSO, TSO, or market can infer the property it needs without recovering vehicle-level data. For network applications, this may require nodal or feeder labels; for sustained products, cumulative energy and recovery constraints; for user reliability, confidence or contract class. Hierarchical representations could expose several resolutions of the same fleet---for example, a compact energy envelope for bulk scheduling and a location-resolved region for local congestion management. Evaluation should measure both compression and the frequency with which upper-level schedules fail during disaggregation or network validation.

\subsection{End-to-end uncertainty propagation}

Confidence should be traceable across the delivery chain. A future interface should report a capability together with its operating conditions, for example, ``20~MW for 30~min at node group \(n\), with 95\% calibrated availability under the stated information set.'' Achieving this requires propagation of mobility, user, network, and activation uncertainty without either discarding dependence or repeatedly applying independent worst-case margins. Distributional forecasts should be recalibrated as tariffs, fleet composition, seasons, and charging infrastructure change. Evaluation should include reliability diagrams, conditional coverage during system stress, and realized non-delivery frequency rather than only average forecast error.

\subsection{Integrated modelling across mobility and power-system interfaces}

Dependable EV flexibility does not require one monolithic model of transport, distribution, transmission, and markets. It requires interoperable models whose exchanged states and constraints preserve causality. Standardized interface objects could include mobility-conditioned energy envelopes, network-feasible operating regions, confidence metadata, activation history, and recovery obligations. Such modularity would allow transport researchers, aggregators, DSOs, and market operators to retain domain-specific models while avoiding hidden re-assumptions at interfaces. Co-simulation and digital-twin environments add evidence only when they expose these interfaces explicitly and are validated against synchronized vehicle, charger, network, and market data. Multi-objective charging studies already show why this matters: charging schedules designed for lower carbon intensity or renewable-curtailment absorption can differ from schedules aimed at peak-demand mitigation, and these objectives can trade off rather than align automatically \cite{DixonCarbon2020,Kang2023}. An integrated model must therefore preserve the system constraint or value signal associated with each objective rather than collapse them into a single generic flexibility metric.

\subsection{Delivery-oriented validation and benchmarking}

Benchmarking should move beyond cost savings and feasible-region volume. A basic delivery metric is
\begin{equation}
\eta^{\mathrm{del}}=\frac{F^{\mathrm{real}}}{F^{\mathrm{commit}}},
\label{eq:delivery_ratio}
\end{equation}
where \(F^{\mathrm{real}}\) and \(F^{\mathrm{commit}}\) are the realized and committed quantities for the same nonzero service commitment, delivery interval, location, and direction. The ratio should be accompanied by the measurement convention and any treatment of over-delivery. It should be reported together with non-delivery frequency, activation tracking error, network violations, user-service violations, rebound energy, recovery time, and the economic cost of risk margins. Benchmarks should span synthetic stress tests, replay of large historical datasets, hardware-in-the-loop tests, and field deployments. Benchmarks must include rare-event conditions because an EV resource may appear dependable in average operation yet fail when low vehicle availability, network stress, and high service activation coincide. Open, privacy-preserving datasets that synchronize charging sessions with feeder state and market signals would substantially improve comparability.

\subsection{Deliverability-aware flexibility products and certification}

Markets ultimately need a compact statement of resource quality. A future \emph{flexibility certificate} could describe a qualified capability as
\begin{equation}
\mathcal C^{\mathrm{flex}}=\{P,E,D,\tau,n,\alpha,T^{\mathrm{avail}},R^{\mathrm{rec}}\},
\label{eq:certificate}
\end{equation}
where \(R^{\mathrm{rec}}\) denotes recovery requirements or limits. Such a certificate need not be a literal traded document; it is a design concept for standardizing what an aggregator communicates and what a market accredits. Certification could be updated from measured performance so that repeatedly reliable portfolios gain greater accredited capacity while poorly calibrated resources are derated. This would align remuneration with the engineering quality of flexibility and create incentives for better user contracts, forecasting, interoperability, and network coordination.

Standardization efforts such as ISO~15118-20 and IEEE~3334-2026 provide pieces of this interface, while distributed-resource market reforms provide the regulatory pathway for aggregated participation \cite{ISO1511820,IEEE3334,FERC2222}. The remaining research task is to connect device interoperability, network feasibility, statistical confidence, and market accountability in one resource definition. If successful, EV flexibility could mature from a modeled opportunity into a dependable system resource whose performance is comparable across aggregators and jurisdictions.

\begin{table*}[t]
\centering
\caption{Challenge--perspective mapping for deliverable EV flexibility.}
\label{tab:future_mapping}
\scriptsize
\begin{tabularx}{\textwidth}{>{\bfseries}p{2.7cm} p{3.25cm} p{3.6cm} X}
\toprule
Current challenge & Root cause & Research requirement & Delivery-oriented evaluation \\
\midrule
Information loss in aggregation & compression removes states required downstream & decision-specific, information-preserving aggregate interfaces & disaggregation feasibility, network violations, region conservatism \\
Uncertainty lost across interfaces & local stochastic models export deterministic outputs & calibrated confidence propagation from mobility to market commitment & conditional coverage, non-delivery frequency, calibration drift \\
Fragmented cross-interface models & each discipline simplifies mechanisms outside its scope & interoperable mobility--aggregator--DSO--market models and data interfaces & end-to-end feasibility under shared scenarios and synchronized data \\
Validation before actual delivery & simulation metrics stop at optimization or prediction & multi-level benchmarks from replay to field activation & \(\eta^{\mathrm{del}}\), tracking error, user/network violations, recovery cost \\
Products ignore flexibility quality & settlement emphasizes nominal MW/MWh & deliverability-aware qualification, accreditation, and performance-based certification & value by duration, location, confidence, response, and realized performance \\
\bottomrule
\end{tabularx}
\end{table*}

\FloatBarrier
\section{Conclusions}
\label{sec:conclusion}

EVs are often described as one of the largest emerging sources of distributed flexibility, but battery capacity and charger power alone do not determine the resource available to a power system. This review has argued that EV flexibility should be assessed through a delivery chain in which potential capability is progressively transformed into accessible, network-feasible, and firm flexibility, followed by an observed delivery response. The distinction is consequential because each stage is limited by a different mechanism: physical and mobility states bound what vehicles can provide; user contracts determine what aggregators can access; distribution constraints determine what can be delivered at a location; uncertainty and service requirements determine what can be credibly committed; and measurement and verification determine what can ultimately be settled.

Organizing the literature around this chain reveals both progress and fragmentation. Vehicle and fleet models increasingly capture heterogeneous charging behavior using large datasets and set-based aggregation. Network-aware formulations now distinguish fleet potential from distribution-deliverable capability. Risk-aware and probability-guaranteed approaches make the reliability of commitments more explicit, while field trials demonstrate that commercial EVs can follow real grid-service signals. Yet these advances are not consistently connected. Information relevant to feasibility can be removed during aggregation, uncertainty can disappear when capability crosses an organizational interface, market models can assume network feasibility, and validation often stops before committed response is measured in operation.

The resulting research objective is to make EV flexibility \emph{dependable}. Information-preserving aggregation, end-to-end uncertainty propagation, interoperable mobility--grid--market interfaces, delivery-oriented benchmarks, and deliverability-aware product design can shift the field toward resources that are credible to operators and accountable to markets. Under this perspective, the central performance question becomes not ``How many MW of EV flexibility exist?'' but ``How many MW can be delivered, for how long, where, with what confidence, and with what verified performance?'' Answering that question is essential if large EV fleets are to evolve from promising flexible loads into system resources that can be planned, operated, procured, and remunerated on the same dependable basis as other forms of flexibility.

\section*{Declaration of competing interest}
The author declares no known competing financial interests or personal relationships that could have appeared to influence the work reported in this manuscript.

\section*{Data availability}
No new datasets were generated or analyzed for this review. All sources discussed are cited in the reference list.

\bibliographystyle{elsarticle-num-names}
\bibliography{references}
\end{document}